\documentclass[12pt,reqno]{amsart}
\usepackage[T1]{fontenc}
\usepackage{lmodern,amsmath,amssymb,mathtools}
\usepackage[a4paper,top=32mm,bottom=32mm,left=30mm,right=30mm]{geometry}
\usepackage[expansion=false]{microtype}
\usepackage[hidelinks]{hyperref}
\hypersetup{pdftitle={Noncompactness for the sigma-k-Yamabe problem},pdfauthor={Chuanqiang Chen, Zhenghuan Gao, and Wangzhe Wu}}
\newtheorem{theorem}{Theorem}[section]
\newtheorem{lemma}[theorem]{Lemma}
\newcommand{\Ric}{\operatorname{Ric}}
\newcommand{\tr}{\operatorname{tr}}
\numberwithin{equation}{section}
\allowdisplaybreaks[2]
\title[Noncompactness for the $\sigma_k$-Yamabe problem]{Noncompactness for the $\sigma_k$-Yamabe problem}
\author[Chuanqiang Chen]{Chuanqiang Chen}
\address{School of Mathematics and Statistics,
Ningbo University, Ningbo, Zhejiang, China}
\email{chenchuanqiang@nbu.edu.cn}

\author[Zhenghuan Gao]{Zhenghuan Gao}
\address{School of Mathematics and Statistics, Xi'an Jiaotong University, Xi'an, Shaanxi, China}
\email{gzhmath@xjtu.edu.cn}

\author[Wangzhe Wu]{Wangzhe Wu}
\address{School of Mathematics and Statistics,
Ningbo University, Ningbo, Zhejiang, China}
\email{wuwz18@mail.ustc.edu.cn}
\date{}
\subjclass[2020]{Primary 53C21, 35J60}
\keywords{Schouten tensor, fully nonlinear Yamabe problem, noncompactness, blow-up}
\begin{document}
\begin{abstract}
For each $k\ge2$ and every $n>N(k)$, we construct a smooth
$k$-admissible metric $h$ on $\mathbb S^n$, not conformally equivalent to the round metric, such that the set of smooth metrics $g\in[h]$ satisfying $\sigma_k(g^{-1}A_g)=1$ is noncompact. Together with the compactness theorem in our companion paper, this gives the sharp dimension bound $N(k)$. For $k=2,3$ the examples exist in every dimension $n\ge27$. For $k=2$ this gives another proof of the result of Deng, Lu and Wei. We join two antipodal bubbles by a radial solution and determine their scale and position by computing two projections of the curvature equation.
\end{abstract}
\maketitle
\section{Introduction}

\subsection{The \texorpdfstring{$\sigma_k$}{sigma-k}-Yamabe equation and main result}

Let $(M^n,h)$ be a smooth closed connected Riemannian manifold with $n\ge3$. For $g\in [h]$, its Schouten tensor is 
\begin{equation}\label{intro:schouten}
 A_g:=\frac{1}{n-2}\left(\Ric_g-\frac{R_g}{2(n-1)}g\right).
\end{equation}
For a self-adjoint endomorphism $S$, let $\lambda(S)$ be its eigenvalue vector and write $\sigma_k(S):=\sigma_k(\lambda(S))$,
where $\sigma_k$ is the $k$th elementary symmetric polynomial. The G\aa rding cone is
\begin{equation}\label{intro:cone}
 \Gamma_k:=\{\lambda\in\mathbb R^n:\sigma_j(\lambda)>0
                         \text{ for }1\le j\le k\}.
\end{equation}
A metric $g$ is $k$-admissible if
$\lambda(g^{-1}A_g)\in\Gamma_k$ at every point. On this cone, we set
\begin{equation}\label{intro:Fk}
           F_k:=\left(\frac{\sigma_k}{\binom nk}\right)^{1/k},
           \qquad F_k(I)=1 .
\end{equation}
The operator is increasing and concave, as in the theory of Hessian equations~\cite{lit1-cns}. For the conformal
formulation and the role of the Schouten tensor, see \cite{lit1-via,lili}.

We consider smooth metrics $g=e^{2u}h$ satisfying
\[
 \sigma_k(g^{-1}A_g)=1,\qquad \lambda(g^{-1}A_g)\in\Gamma_k.
\]
The \(\sigma_k\)-Yamabe problem concerns the existence of such metrics. We use the normalization $F_k=1$ in the construction. Multiplying the resulting metric by $\binom nk^{1/k}$ gives a solution with $\sigma_k=1$, since
\begin{equation}\label{intro:normalization}
 \sigma_k((cg)^{-1}A_{cg})
 =c^{-k}\sigma_k(g^{-1}A_g)
 \qquad(c>0).
\end{equation}

In the round conformal class the solution set is noncompact. Indeed, take the round metric $g_*$ of sectional curvature $2$ and its pullback $g_a$ by $y\mapsto ay$ in stereographic coordinates. Then
\[
 g_*=\frac{|dy|^2}{(1+|y|^2/2)^2},
 \qquad
 g_a=\frac{a^2|dy|^2}{(1+a^2|y|^2/2)^2},
 \qquad a>0.
\]
Since $g_*^{-1}A_{g_*}=I$, each $g_a$ satisfies $F_k(g_a^{-1}A_{g_a})=1$.
At the origin $g_a(0)=a^2g_*(0)$, which is unbounded as
$a\to\infty$. The same holds after rescaling to $\sigma_k=1$
by \eqref{intro:normalization}.

Viaclovsky \cite{via02} conjectured that the set of solutions to the \(\sigma_k\)-Yamabe problem is compact in each $k$-admissible conformal class other than the round class. For $2\le k<n/2$, Sheng, Trudinger and Wang~\cite{stw12} raised the compactness question and suggested that compactness may fail in high dimensions.
Li and Nguyen~\cite{linguyen} formulated the question for a larger class of fully nonlinear equations. See also
\cite{lit1-lngreen}.

For each $k\ge2$, what is the first dimension in which
compactness can fail outside the round conformal class?
Let $N(k)$ be the integer in the middle column of the following table.
\begin{equation}\label{intro:threshold}
 \begin{array}{c|c|c}
 k & N(k) & N(k)+1 \\ \hline
 2,3          &26&27\\
 4            &27&28\\
 5,6          &28&29\\
 7\le k\le9   &2k+15&2k+16\\
 10,11        &34&35\\
 12\le k\le25 &2k+11&2k+12\\
 26,27        &62&63\\
 k\ge28       &2k+7&2k+8
 \end{array}
\end{equation}

\begin{theorem}\label{sharpness}
Let $k\ge2$ and $n\ge N(k)+1$.
There exists a smooth $k$-admissible metric $h$ on $\mathbb S^n$ such that $(\mathbb S^n,h)$ is not conformally diffeomorphic to the round sphere and $[h]$ contains a sequence of smooth $k$-admissible metrics $g_j=e^{2u_j}h$ satisfying
\begin{equation}\label{intro:blowup}
 \sigma_k(g_j^{-1}A_{g_j})=1,\qquad
 \max_{\mathbb S^n} u_j\longrightarrow\infty .
\end{equation}
\end{theorem}

For $k=2$, Deng, Lu and Wei~\cite[Theorem~1.1]{dlw} constructed noncompact examples in every dimension $n\ge27$. They also showed that the energies of their solutions approach the two-bubble level from below.
Theorem~\ref{sharpness} gives a different proof of their
noncompactness result and extends the construction to all
$k\ge3$.

In our companion paper~\cite{cgw} we prove compactness for
$n\le N(k)$ on smooth closed connected $k$-admissible manifolds which are not conformally diffeomorphic to the round sphere. Together, these two results determine the sharp dimension threshold for compactness of the $\sigma_k$-Yamabe problem for every $k\ge3$.

\subsection{Previous results}

For $k=1$, Brendle~\cite{lit1-brendle} constructed noncompact examples for the Yamabe problem in dimensions $n\ge52$. Brendle and Marques~\cite{lit1-bm} extended the construction to $25\le n\le51$. Together with the compactness theorem of Khuri, Marques and Schoen~\cite{kms}, these results give the sharp dimension bound $24$ for Yamabe compactness.


Let $(M,h)$ be a closed Riemannian manifold with a $k$-admissible metric $h$, and assume that $(M,h)$ is not conformally diffeomorphic to the round sphere. On closed manifolds with a \(k\)-admissible metric which is not conformally diffeomorphic to the round sphere, Gursky and Viaclovsky~\cite{gv} proved compactness for $n<2k$ and Trudinger and Wang~\cite{lit1-tw-critical} treated the borderline case $n=2k$. See also Li and Nguyen~\cite{linguyen}. For $n>2k$, Li and Nguyen~\cite[Theorem~1.3]{linguyen} proved compactness under a uniform lower bound for the Ricci curvature of the solution metrics. 
In our construction, the background metric can be chosen arbitrarily close to the round metric in $C^2$, whereas the Ricci curvature of the solution metrics tends to $-\infty$ in the radial direction at the center of the neck. See \eqref{nc:neck-ricci}.

Two compactness results restrict the choice of the background metric $h$ in Theorem~\ref{sharpness}. By the theorem of Li and Li~\cite{lili-first} for locally conformally flat manifolds, its Weyl tensor $\mathcal W_h$ must be nonzero somewhere. On the other hand, since $n\ge27$, the compactness theorem of Li and Nguyen~\cite{lnweyl} implies that at some point $p$ we must have
\[\mathcal W_h(p)=0,\qquad \nabla_h\mathcal W_h(p)=0.\]
For the metric in \eqref{nc:critH} we take $p$ to be the origin in stereographic coordinates. Its Weyl tensor is nonzero at the nearby points $2^{-j}e_n$ for all large $j$.

\subsection{Strategy of the proof}

We join two antipodal bubbles by a radial solution of the \(\sigma_k\)-Yamabe equation on a cylinder.
Chang, Han and Yang~\cite{lit34-chy} classified the singular radial solutions on annuli. Catino and Mazzieri~\cite{cm} joined two compact nondegenerate
$\sigma_k$-Yamabe metrics by a neck modeled on the
$\sigma_k$-Schwarzschild metric. Mazzieri and Segatti~\cite{ms} constructed complete metrics with Delaunay type ends. In our construction, both bubbles concentrate as the neck shrinks. A key difficulty is to construct the entire sequence of solutions in the
conformal class of a single smooth metric on the sphere.

Deng, Lu and Wei~\cite{dlw} constructed a blowing-up sequence of solutions by joining two antipodal bubbles by a Schwarzschild bridge. For $k=2$ the first Newton tensor \(T_1(A_g):=(\tr_g A_g)g-A_g\) is divergence free by the contracted Bianchi identity. The resulting variational structure allows them to relate the projection coefficients to the derivatives of a reduced energy. For $k\ge3$, however, the divergence of the Newton tensor of order $k-1$ involves the Cotton tensor and need not vanish~\cite{bg-variational}. Consequently, the variational approach is no longer available in general. To overcome this difficulty, we compute the projection coefficients directly for all $k\ge2$.

We impose antipodal symmetry and invariance under reflections in each of the first $n-1$ coordinates. Under these reflection symmetries, the kernel of the linearized operator at a round bubble reduces to a two-dimensional space spanned by the dilation mode and the translation mode along the last coordinate axis. We first solve the projected equation and then adjust the scale and the center of the bubble to make both projection coefficients vanish. 

The key observation is that the first Newton tensor $T_1(g-A_g)$ is divergence-free and vanishes at the round metric $g_*$. The resulting integral identity \eqref{dim:newton-flux} allows us to express the quadratic contributions to both projections in terms of the first variation of the Schouten endomorphism, thereby avoiding a second-order expansion of the scalar curvature.
See Lemma~\ref{nc:flux-lemma}.

Following Brendle and Marques~\cite{lit1-bm}, we perturb the round metric by a homogeneous quadratic tensor multiplied by a polynomial in a squared distance. The two projections impose different sign conditions on the polynomial. We seek a polynomial for which the leading quadratic term in the scale projection changes sign as the scale varies, while the leading coefficient of the displacement in the translation projection remains positive throughout the same interval. In Section~\ref{nc:round}, Lemmas~\ref{dim:negative} and~\ref{nc:sign} show that the four polynomials in \eqref{nc:trials} suffice to cover all the dimensions in Theorem~\ref{sharpness}.

We take the polynomial variable to be the squared distance to the last coordinate axis, with one exception. When $(k,n)=(27,63)$, the quadratic form associated with the scale projection is positive definite on the space of polynomials of degree at most one in this variable. Replacing it by the squared distance to the origin yields the required negative direction.

In Section~\ref{nc:background}, we construct a single smooth background metric by placing perturbations near a sequence of points on the last coordinate axis converging to the origin. By Lemma~\ref{nc:cancellation}, the linear term in the metric perturbation vanishes pointwise for radial profiles. Since the mass of the radial solution is of order $\lambda^{n-2k}$ at scale $\lambda$, we choose the size of the perturbation to be of order $\lambda^{(n-2k)/2}$ so that its quadratic contribution balances the mass term. A difficulty arises when $(n-2k)/2$ equals the degree $d$ of the perturbation. In this case, the coefficient of the highest-degree term no longer decays, and cutting off this term separately near each center would destroy the continuity of the $d$th derivatives at the origin. We overcome this difficulty by retaining a common term of highest-degree at all centers.

In Section~\ref{nc:weights}, we establish uniform estimates
for the linearized problem by treating the spherical mean
and the nonradial part of the correction separately.
This decomposition yields an additional factor of the
radius in the estimate for the nonradial part on the neck,
which is crucial for controlling the translation projection.
The case $k=2$ requires a more delicate estimate, since
the decay argument used for $k\ge3$ no longer applies.
The uniform inverse estimate in Lemma~\ref{nc:inverse}
then allows us to solve the nonlinear projected equation
by a contraction mapping argument in
Lemma~\ref{nc:nonlinear}.


In Section~\ref{nc:projection}, we derive the asymptotic expansions of the two projections in Lemma~\ref{nc:reduction}. A further difficulty arises in the translation projection, whose leading term contains an additional factor $\rho_j$ tending to zero in the transverse case. Consequently, an error of order $o(\varepsilon^2)$ is insufficient to determine its sign. Exploiting the oddness of the translation mode in the last coordinate, we extract the odd part of the error before passing to the limit and use \eqref{nc:odd-tail} to control its contribution along the neck. This yields the sharper remainder estimate $o(\varepsilon^2\rho_j)$.

Finally, the sign conditions in \eqref{nc:face-signs} on opposite sides of a rectangle in the parameter space allow us to apply Brouwer's fixed point theorem to obtain a common zero of the two projection coefficients, thereby completing the construction.

\section*{Acknowledgments}
The authors would like to thank Prof. Bin Deng for valuable comments and suggestions.

\section{The two projections at the round metric}\label{nc:round}

Throughout this section, we fix $k\ge2$ and $n>N(k)$, where \(N(k)\) is defined in \eqref{intro:threshold}. We compute the quadratic terms in the projections of the curvature equation onto the test functions obtained by dilating and translating the round metric. Our aim is to choose a perturbation for which the scale projection changes sign while the derivative of the translation projection has a fixed sign. The precise sign conditions needed in Section~\ref{nc:projection} are established in Lemma~\ref{nc:sign}.

The metric perturbations considered in this section are products of a homogeneous quadratic tensor and a polynomial of degree $J$ in a squared distance. Their degree is therefore $d=2J+2$.  Depending on the dimension $n$, we choose $J$ as follows.
\begin{equation}\label{nc:degree}
 \begin{array}{c|cccc}
 n & 27,28 & 29\le n\le34 &35\le n\le62 &n\ge63\\ \hline
 J & 4 & 3 & 2 & 1 \\
 d & 10 & 8 & 6 & 4
 \end{array}
\end{equation}
In each column, \eqref{intro:threshold} gives
$n>N(k)$ if and only if $k\le\lfloor n/2\rfloor-d$.
In particular,
\begin{equation}\label{nc:inequalities}
 2d\le n-2k,\qquad \omega:=n-2d-4>0 .
\end{equation}
The first inequality ensures that the coefficients of the
perturbation in \eqref{nc:ax-data} stay bounded as the scale
tends to zero. In the equality case the degree-$d$ term is
independent of the scale. The second inequality gives convergence
of the integrals below. In fact $\omega\ge3$ since $n\ge27$ and
$d\le10$.

\subsection{The conformal change and the two test functions}

In this subsection, we derive an explicit formula for the
quadratic terms in the projections of the curvature equation
onto the dilation and translation modes at the round metric.
The main observation is that an integral identity for the
first Newton tensor of $g-A_g$ allows us to compute both
projections without expanding the scalar curvature to
second order.

We write $I$ for the Euclidean metric or the identity matrix,
as appropriate, and $D$ and $D^2$ for the Euclidean gradient
and Hessian. For a metric $b$ and a smooth function $u$,
the conformal change formula is
\begin{align}
 W_b[u]&:=b^{-1}\left(A_b-\nabla_b^2u+du\otimes du-\frac12|du|_b^2 b\right),\label{inner:conformal}\\
 (e^{2u}b)^{-1}A_{e^{2u}b}&=e^{-2u}W_b[u].\label{inner:raise}
\end{align}
Here $W_b[u]=b^{-1}A_{e^{2u}b}$ uses $b$ to raise the index.
For any metric $b$, write
\begin{equation}\label{12131652}
 J_b:=\tr_b A_b=\frac{R_b}{2(n-1)}.
\end{equation}
On $\mathbb R^n$, put
\begin{equation}\label{12141603}
 t:=|y|,\qquad B:=1+\frac{t^2}{2},\qquad
 g_*:=B^{-2}|dy|^2 .
\end{equation}
The metric $g_*$ has sectional curvature $2$ and satisfies
$g_*^{-1}A_{g_*}=I$. A subscript $*$ refers to this metric.
The pullbacks of $g_*$ under $y\mapsto e^\xi y$ and
$y\mapsto y+\xi e_n$ are $e^{-2u_i}g_*$, where
\[
 u_0=\log B(e^\xi y)-\log B(y)-\xi,\qquad
 u_1=\log B(y+\xi e_n)-\log B(y).
\]
Differentiating at $\xi=0$ gives the two test functions
\begin{equation}\label{dim:tests}
 \begin{aligned}
 \mathcal X_0&:=y\cdot\partial_y,&
 \Phi_0&:=\mathcal X_0(\log B)-1=\frac{t^2-2}{t^2+2},\\
 \mathcal X_1&:=\partial_{y_n},&
 \Phi_1&:=\mathcal X_1(\log B)=\frac{y_n}B .
 \end{aligned}
\end{equation}
With the convention $\Delta_g u:=\operatorname{div}_g(g^{-1}du)$,
taking the trace in \eqref{inner:conformal}--\eqref{inner:raise} gives
\[
 J_{e^{-2u}g_*}
 =e^{2u}\left(n+\Delta_*u-\frac{n-2}{2}|du|_*^2\right).
\]
For $u=u_i$ the left side is $n$ for all $\xi$, since we have
pulled back the round metric. At $\xi=0$ we have $u_i=0$ and
$\partial_\xi u_i=\Phi_i$. Differentiation therefore gives
\begin{equation}\label{nc:kernel}
 (\Delta_*+2n)\Phi_i=0,\qquad i=0,1.
\end{equation}

We now choose variations for which the linear term in the
curvature equation vanishes. Let $H$ be a symmetric matrix polynomial
of degree at most $d$ satisfying
\begin{equation}\label{nc:polynomial}
 Hy=0,\qquad \tr H=0,\qquad \operatorname{div}_I H=0 .
\end{equation}
Here $(\operatorname{div}_I H)_j:=\sum_i\partial_iH_{ij}$. For $\xi\in\mathbb R$ set
\[
 \beta_\xi:=\exp(\xi H),\qquad K_\xi:=B^{-2}\beta_\xi .
\]
By \eqref{nc:polynomial}, the matrix exponential satisfies
$\beta_\xi y=y$ and $\det\beta_\xi=e^{\xi\tr H}=1$.
Since $DB=y$, we have $\beta_\xi^{-1}dB=\mathcal X_0$ and
$|dB|_{\beta_\xi}^2=t^2$. The Hessian of $B$ is half the
Lie derivative of $\beta_\xi$ along its gradient. Hence
\[
 2(\nabla_{\beta_\xi}^2 B)_{ij}
 =(\mathcal L_{\mathcal X_0}\beta_\xi)_{ij}
 =\mathcal X_0((\beta_\xi)_{ij})+2(\beta_\xi)_{ij},
\]
where the last equality uses $\partial_i\mathcal X_0^a=\delta_i^a$.
Below $\mathcal X_i$ acts on the Cartesian components of a tensor.

For $b=\beta_\xi$ and $u=-\log B$ in \eqref{inner:conformal},
we have $-\nabla_b^2u+du\otimes du=B^{-1}\nabla_b^2B$.
Since $B-t^2/2=1$, \eqref{inner:raise} yields
\begin{equation}\label{nc:schouten-path}
 K_\xi^{-1}A_{K_\xi}
 =I+B^2\beta_\xi^{-1}A_{\beta_\xi}
    +\frac B2\beta_\xi^{-1}\mathcal X_0(\beta_\xi).
\end{equation}
The last term has zero trace since
$\tr(\beta_\xi^{-1}\mathcal X_0(\beta_\xi))
=\mathcal X_0(\log\det\beta_\xi)=0$.
Thus \eqref{12131652} gives
\begin{equation}\label{nc:J-trace}
 J_{K_\xi}=n+\frac{B^2}{2(n-1)}R_{\beta_\xi}.
\end{equation}

For curvature tensors, a prime denotes the derivative at $\xi=0$
along $\beta_\xi$.
The linearized Ricci tensor at $I$ is
\begin{equation}\label{nc:ricci-var}
 2(\Ric'_I[H])_{ij}
 =\partial_i(\operatorname{div}_I H)_j
  +\partial_j(\operatorname{div}_I H)_i
  -\partial_i\partial_j\tr H-\Delta_I H_{ij}.
\end{equation}
By \eqref{nc:polynomial} only the last term remains.
Taking the trace gives $R'_I[H]=0$, so
$A'_I[H]=-\Delta_I H/(2(n-2))$ by \eqref{intro:schouten}.
Since $A_I=0$ and $\mathcal X_0(I)=0$, differentiating
\eqref{nc:schouten-path} gives
\begin{equation}\label{nc:TK}
 T(H):=\left.\partial_\xi(K_\xi^{-1}A_{K_\xi})\right|_{\xi=0}
 =\frac B2\mathcal X_0(H)-\frac{B^2}{2(n-2)}\Delta_I H,\qquad
 \tr T(H)=0 .
\end{equation}

Write $p:=n-1$ and let $[\xi^2]$ denote the coefficient of $\xi^2$.
To compute the next term, use
\[
 \sigma_k(I+M)=\binom nk+\binom{n-1}{k-1}\tr M
       +\binom{n-2}{k-2}\frac{(\tr M)^2-\tr(M^2)}2+O(|M|^3).
\]
Indeed, in the expansion of $\sigma_k(1+\lambda_1,\ldots,1+\lambda_n)$
each $\lambda_i$ occurs in $\binom{n-1}{k-1}$ products and each
$\lambda_i\lambda_j$ with $i<j$ in $\binom{n-2}{k-2}$ products.
For $M=K_\xi^{-1}A_{K_\xi}-I$, \eqref{nc:TK} gives
\[
 \tr M=J_{K_\xi}-n=O(\xi^2),\qquad
 \tr(M^2)=\xi^2|T(H)|_*^2+O(\xi^3),
\]
since $T(H)$ is symmetric in the metric $g_*$. Consequently
\begin{equation}\label{nc:SK}
 S(H):=\frac{[\xi^2]\sigma_k(K_\xi^{-1}A_{K_\xi})}{\binom{n-1}{k-1}}
 =[\xi^2]J_{K_\xi}-\frac{k-1}{2p}|T(H)|_*^2 .
\end{equation}
By \eqref{intro:Fk} and $\binom{n-1}{k-1}/\binom nk=k/n$,
\[
 F_k(K_\xi^{-1}A_{K_\xi})=1+\frac{\xi^2}{n}S(H)+O(\xi^3).
\]
The error estimate holds on fixed balls. Although $H$ may grow
at infinity, its quadratic contribution can be integrated
against both test functions in \eqref{dim:tests}. Set
\begin{equation}\label{nc:F}
 \mathcal F_i(H):=-2p\int_{\mathbb R^n}\Phi_i S(H)\,dv_*,\qquad i=0,1 .
\end{equation}
By \eqref{nc:TK}, $|T(H)|_*\le C(1+t)^{d+2}$. The quadratic
terms in $R_{\beta_\xi}$ are bounded by
$C(|H||D^2H|+|DH|^2)$. Thus \eqref{nc:J-trace} and \eqref{nc:SK} give
$|S(H)|\le C(1+t)^{2d+4}$. Since $dv_*=B^{-n}\,dy$
and $|\Phi_i|\le1$, for $R\ge1$ we have
\[
 \int_{t>R}|\Phi_i S(H)|\,dv_*
 \le C\int_R^\infty t^{2d+4-n}\,\frac{dt}{t}
 =O(R^{-\omega})
\]
by \eqref{nc:inequalities}.

The second term in \eqref{nc:SK} is determined by the
first variation $T(H)$, whereas the first term involves
the second variation of the scalar curvature.
Since we are interested only in its projections onto
$\Phi_0$ and $\Phi_1$, we can avoid computing this
second variation pointwise.
The following lemma expresses both projections in terms
of $H$ and the first variation of the Schouten endomorphism.

\begin{lemma}\label{nc:flux-lemma}
For $H$ satisfying \eqref{nc:polynomial} and $i=0,1$, we have
\begin{equation}\label{nc:newton}
 \mathcal F_i(H)=\int_{\mathbb R^n}
 \big\{\tr(T(H)\mathcal X_i(H))+(k-1)\Phi_i |T(H)|_*^2\big\}\,dv_* .
\end{equation}
\end{lemma}

\begin{proof}
To compute the integral of the first term in \eqref{nc:SK}
without expanding $R_{\beta_\xi}$ to second order, we use the
first Newton tensor of $g-A_g$,
\[
 T_1(g-A_g):=\tr_g(g-A_g)g-(g-A_g)=A_g+(n-1-J_g)g .
\]
It vanishes at $g_*$ and is divergence free since
$\operatorname{div}_g A_g=dJ_g$ by the contracted Bianchi identity.
Using $(\mathcal L_Xg)_{ij}=\nabla_iX_j+\nabla_jX_i$ and symmetry,
we integrate by parts on $\Omega:=\{|y|<R\}$ with outward unit
normal $\nu_g$ to get
\begin{equation}\label{dim:newton-flux}
 \int_\Omega\langle T_1(g-A_g),\mathcal L_Xg\rangle_g\,dv_g
 =2\int_{\partial\Omega}T_1(g-A_g)(X,\nu_g)\,dS_g .
\end{equation}
Set $g=K_\xi$ and $X=\mathcal X_i$. At fixed $R$, we have
$\mathcal L_{\mathcal X_i}g=\mathcal X_i(g)+2(1-i)g$.
Thus \eqref{dim:tests} gives
\begin{align*}
 g^{-1}\mathcal L_{\mathcal X_i}g
 &=-2\Phi_i I+\beta_\xi^{-1}\mathcal X_i(\beta_\xi)\\
 &=-2\Phi_i I+\xi\mathcal X_i(H)+O(\xi^2).
\end{align*}
By \eqref{nc:TK}, $J_g-n=O(\xi^2)$, so
\[
 g^{-1}T_1(g-A_g)=\xi T(H)+O(\xi^2),\qquad
 \tr_g T_1(g-A_g)=-p(J_g-n).
\]
The pairing in \eqref{dim:newton-flux} is the trace of the
product of these two endomorphisms. The term $-2\Phi_i I$
only involves the trace of the Newton tensor. Since $dv_g=dv_*$,
the coefficient of $\xi^2$ on the left is
\[
 \int_\Omega\big(2p\Phi_i[\xi^2]J_{K_\xi}
                  +\tr(T(H)\mathcal X_i(H))\big)\,dv_* .
\]

On $t=R$, $\beta_\xi y=y$ makes $\partial_t$ a unit normal for
$\beta_\xi$, and $\det\beta_\xi=1$ gives the Euclidean area element
for this metric. Thus
\[
 \nu_g=B\partial_t,\qquad dS_g=(R/B)^{n-1}d\theta .
\]
Both are independent of $\xi$. To estimate the quadratic boundary
term, use \eqref{nc:schouten-path}. The terms from
$\beta_\xi^{-1}A_{\beta_\xi}$ contain two derivatives
in total, while those from
$\beta_\xi^{-1}\mathcal X_0(\beta_\xi)$ contain one.
Lowering the index with $g$ also gives a product of $H$ and $T(H)$.
Hence, for $R\ge1$,
\begin{align*}
 \big|[\xi^2]T_1(g-A_g)\big|_*
 &\le C B^2\big(|H||D^2H|+|DH|^2\big)
       +CBR|H||DH|+C|H||T(H)|_*\\
 &\le CR^{2d+2}.
\end{align*}
Since $|\mathcal X_i|_*\le R/B(R)$, the quadratic boundary term
is bounded by
\[
 CR^{2d+2}\left(\frac R{B(R)}\right)^n=O(R^{2d+2-n})=o(1).
\]
Letting $R\to\infty$ in the quadratic coefficient of
\eqref{dim:newton-flux} therefore gives
\[
 -2p\int_{\mathbb R^n}\Phi_i[\xi^2]J_{K_\xi}\,dv_*
 =\int_{\mathbb R^n}\tr(T(H)\mathcal X_i(H))\,dv_* .
\]
Now \eqref{nc:SK} and \eqref{nc:F} give \eqref{nc:newton}.
\end{proof}

\subsection{The quadratic tensor and the moment matrix}

Write $y=(y',y_n)$. Since we will move the center along the
last axis, we need a tensor that still satisfies
\eqref{nc:polynomial} after any translation in $y_n$.
Let $c_{ij}=c_{ji}$ with $c_{12}=c_{34}=1$,
$c_{13}=c_{24}=-1$ and all other entries zero.
Define a symmetric matrix $A$ with
last row and column zero by
\begin{align}
 A_{ii}(y'):=\sum_{j\ne i} c_{ij}y_j^2,\qquad
 A_{ij}(y'):=-c_{ij}y_iy_j\quad (1\le i\ne j\le n-1).
 \label{nc:A}
\end{align}
All sums here are over the first $n-1$ indices.
In each row, the diagonal and off-diagonal terms in $Ay$ cancel.
Thus $Ay=Ae_n=0$. The row and column sums of $(c_{ij})$ vanish,
so $\tr A=0$ and
\[
 (\operatorname{div}_I A)_i=-y_i\sum_{j\ne i}c_{ij}=0,\qquad
 \Delta_I A_{ii}=2\sum_{j\ne i}c_{ij}=0.
\]
The off-diagonal entries are also harmonic. For any smooth
function $f$ of $|y'|^2$ and $y_n$, $Df$ lies in the span of $y$
and $e_n$. Hence $\operatorname{div}_I(fA)=A\,Df=0$ and $fA$
satisfies all three identities in \eqref{nc:polynomial}.
This remains true after replacing $y_n$ by $y_n+\xi$.

Put $z_\perp(y):=|y'|^2/2$ and choose
\begin{equation}\label{nc:variables}
 (\delta_\perp,z):=\begin{cases}
 (1/2,z_\perp(y))&(k,n)\ne(27,63),\\
 (0,|y|^2/2)&(k,n)=(27,63).
 \end{cases}
\end{equation}
We call these the transverse and full radial cases, respectively.
At $(k,n)=(27,63)$ the degree bound in \eqref{nc:degree} gives
$J=1$. As we show in the proof of Lemma~\ref{dim:negative}, the scale projection
is positive definite on linear polynomials in $z_\perp$, whereas
the choice $z=|y|^2/2$ gives a negative direction.
For both cases set
\begin{equation}\label{dim:radii}
 b:=n/2-3,\qquad a:=b+4-\delta_\perp,\qquad c:=n-2.
\end{equation}
Let $H=AP(z)$, where $\deg P\le J$, and put $Y:=y_nA(y')$.
We use $Y$ to vary the translation projection. Indeed, under
reflection in $y_n$, $H$ is even and $Y$ is odd. By \eqref{nc:TK},
$T$ preserves parity, while $\mathcal X_1$ reverses it.
Since $\Phi_0$ is even and $\Phi_1$ is odd, \eqref{nc:newton} gives
\begin{align*}
 \mathcal F_0(H+\xi Y)&=\mathcal F_0(H)+\xi^2\mathcal F_0(Y),\\
 \mathcal F_1(H+\xi Y)&=\xi D\mathcal F_1(H)[Y].
\end{align*}
Here $D\mathcal F_1(H)[Y]$ is the derivative at $H$ in the
direction $Y$. Thus the translation projection is linear in
$\xi$, while the scale projection changes only to second order.
We normalize both quantities by the same positive constant
\begin{equation}\label{nc:A-mass}
 I_A:=\int_{\mathbb R^n}B|A|^2\,dv_*>0
\end{equation}
and set
\begin{align}
 E_0(P)&:=\mathcal F_0(AP(z))/I_A,\label{nc:EL}\\
 E_1(P)&:=D\mathcal F_1(AP(z))[Y]/I_A.\label{nc:E1}
\end{align}

\smallskip
\noindent\textit{The scale projection.}
To compute $E_0(P)$ we use the normalized moments
\begin{equation}\label{dim:normalized-moment}
 [g]:=\frac1{I_A}\int_{\mathbb R^n}g B|A|^2\,dv_*,
 \qquad \mu_s:=[z^s].
\end{equation}
For either choice in \eqref{nc:variables} we have
$|Dz|^2=2z$, $\Delta_I z=n-2\delta_\perp$ and $Dz\cdot DA=2A$.
Since $\Delta_I A=0$, the product rule gives, for $i\ge1$,
\begin{align*}
 \Delta_I(Az^i)
 &= A\Delta_I(z^i)+2i z^{i-1} Dz\cdot DA\\
 &=i\big(n-2\delta_\perp+2(i-1)+4\big)Az^{i-1}
 =2i(a+i)Az^{i-1}.
\end{align*}
Using $\mathcal X_0(Az^i)=2(1+i)Az^i$ in \eqref{nc:TK}, we get
\begin{equation}\label{dim:monomial-T}
 T(Az^i)=BAz^i V_i,\qquad V_i:=1+i-i(a+i)\frac{B}{cz}.
\end{equation}
Here $V_0=1$. For $i\ge1$ the factor $z^i$ cancels the denominator
$z$, so $z^iV_i$ extends to a polynomial.
Write $P(z)=\sum_{i=0}^J p_i z^i$. Substituting
\eqref{dim:monomial-T} into \eqref{nc:newton} and using
$B\Phi_0=B-2$, we obtain the contribution of each ordered pair
$(i,j)$ to \eqref{nc:EL}, namely
\[
 p_ip_j\big[z^{i+j}\big(2(1+j)V_i+(k-1)(B-2)V_iV_j\big)\big].
\]
Averaging with the term obtained by interchanging $i$ and $j$
gives, with $s=i+j$,
\begin{align}
 E_0(P)&=\sum_{i,j=0}^J p_ip_j M_{ij},\label{eq:tt-energy}\\
 M_{ij}&:=\big[z^s\big((1+j)V_i+(1+i)V_j
                       +(k-1)(B-2)V_i V_j\big)\big].\label{dim:matrix-entry}
\end{align}

\smallskip
\noindent\textit{The moment identities.}
Expanding $V_iV_j$ in \eqref{dim:matrix-entry} gives at most two
powers of $B/(cz)$, and no more than $s=i+j$ powers. Accordingly,
for $0\le s\le2J$ and $0\le m\le\min(2,s)$, write
\[
 w:=\frac{B}{cz},\qquad g_m:=z^sw^m=c^{-m}z^{s-m}B^m .
\]
To compute $[g_m]$, $[Bg_m]$ and $[zg_m]$, we integrate
$\operatorname{div}_I(Xg_m B^{2-n}|A|^2)$ with $X=y$ and $X=Dz$.
One more choice, $X=y_ne_n$, will give the moments needed for
$E_1$. In all three cases $g_m$ is a polynomial of degree $2s$.
As $t=R\to\infty$, the boundary term is bounded by
\[
 C R^{n-1} R^{1+2s} R^{4-2n} R^4=O(R^{2s+8-n})=o(1),
\]
since $2s+8-n\le4J+8-n=-\omega$ by \eqref{nc:inequalities}.
In particular, $b-1-s\ge\omega/2>0$.
Since $DB=y$, differentiating the weight gives
\[
 X\cdot D(g_mB^{2-n})=g_m B^{1-n}
 \left((s-m)B\frac{X\cdot Dz}{z}-(c-m)X\cdot y\right).
\]
We omit the term containing $s-m$ whenever $s=m$.
Otherwise the factor $z^{s-m}$ in $g_m$ cancels the denominator.
For $X=y,Dz$ we have
$X\cdot D|A|^2=4|A|^2$, $X\cdot Dz=2z$. Hence
\[
 (c-m)[(X\cdot y)g_m]
 =\big(\operatorname{div}_I X+4+2(s-m)\big)[Bg_m].
\]
For $X=y$, $\operatorname{div}_I X=n$ and $X\cdot y=2(B-1)$.
For $X=Dz$, $\operatorname{div}_I X=n-2\delta_\perp$ and
$X\cdot y=2z$. Substitution and \eqref{dim:radii} give
\begin{equation}\label{dim:z-ibp}
 \begin{aligned}
 (c-m)[g_m]&=(b-1-s)[Bg_m],\\
 (c-m)[zg_m]&=(a+1+s-m)[Bg_m].
 \end{aligned}
\end{equation}
Subtracting $2[g_m]$ from the formula for $[Bg_m]$, we find
\begin{equation}\label{nc:mom}
 \frac{[(B-2)g_m]}{[g_m]}=\frac{2s+6-m}{b-1-s}.
\end{equation}
For $X=y_ne_n$ we use $\partial_{y_n}A=0$. Thus
\[
 (c-m)[y_n^2g_m]=[Bg_m]+(s-m)\left[\frac{y_n\partial_{y_n}z}{z}Bg_m\right].
\]
By the first identity in \eqref{dim:z-ibp}, we obtain
\begin{equation}\label{nc:axial-moment}
 [y_n^2g_m]=\frac{[g_m]}{b-1-s}
  +\frac{s-m}{c-m}\left[\frac{y_n\partial_{y_n}z}{z}Bg_m\right].
\end{equation}
The last term vanishes in the transverse case.

With $m=0$, \eqref{dim:z-ibp} gives
\begin{equation}\label{nc:recursion}
 \mu_0=1,\qquad \frac{\mu_{s+1}}{\mu_s}=\frac{a+1+s}{b-1-s}.
\end{equation}
For $m<\min(2,s)$, replacing $s$ by $s-1$ in the second
identity of \eqref{dim:z-ibp} replaces $g_m$ by $g_m/z$.
Since $Bg_m/z=cg_{m+1}$, we get
\[
 (c-m)[g_m]=c(a+s-m)[g_{m+1}].
\]
Starting with $[g_0]=\mu_s$ gives
\begin{equation}\label{nc:replacement}
 \frac{[g_1]}{\mu_s}=\frac1{a+s}\quad(s\ge1),\qquad
 \frac{[g_2]}{\mu_s}=\frac{1-1/c}{(a+s)(a+s-1)}\quad(s\ge2).
\end{equation}

\smallskip
\noindent\textit{The matrix entries.}
For $s=i+j$, put $u_{ij}:=ij/(a+s)$ and
$v_{ij}:=(i-1)(j-1)/(a+s-1)$. We claim that
\begin{equation}\label{nc:Emoment}
 \frac{M_{ij}}{(s+2)\mu_s}
 =1+u_{ij}+\frac{k-1}{b-1-s}\left(3+
  \left(7-\frac{2(a+1)}c+2(1-1/c)v_{ij}\right)u_{ij}\right).
\end{equation}
Indeed, by \eqref{dim:monomial-T} and \eqref{nc:replacement},
\begin{equation}\label{nc:linear-moment}
 \frac{[z^sV_i]}{\mu_s}=1+i-\frac{i(a+i)}{a+s}=1+u_{ij}.
\end{equation}
To compute the product, use
\[
 V_iV_j=(1+j)V_i+(1+i)V_j-(1+i)(1+j)+ij(a+i)(a+j)w^2 .
\]
Since $(a+i)(a+j)=(a+1)(a+s-1)+(i-1)(j-1)$,
\eqref{nc:linear-moment} and \eqref{nc:replacement} give
\begin{align*}
 \frac{[z^sV_iV_j]}{\mu_s}
 &=(s+2)(1+u_{ij})-(1+i)(1+j)\\
 &\quad +(1-1/c)(a+1+v_{ij})u_{ij}\\
 &=1+\big(3-(a+1)/c+(1-1/c)v_{ij}\big)u_{ij}.
\end{align*}
It remains to include the factor $B-2$ in \eqref{dim:matrix-entry}.
For a polynomial $f$ in $w$ of degree at most $\min(2,s)$, apply
\eqref{nc:mom} to each power $w^m$. Since $w(w^m)'=mw^m$, we obtain
\[
 (b-1-s)[(B-2)z^s f]=[z^s((2s+6)f-w f')].
\]
For $f=V_iV_j$, the identity $wV_i'=V_i-(1+i)$ gives
$2f-w f'=(1+j)V_i+(1+i)V_j$. Writing $2s+6=2(s+2)+2$ and
using \eqref{nc:linear-moment}, we find
\[
 \frac{(b-1-s)[(B-2)z^sV_iV_j]}{(s+2)\mu_s}
 =2\frac{[z^s V_iV_j]}{\mu_s}+1+u_{ij}.
\]
Substitution in \eqref{dim:matrix-entry} proves \eqref{nc:Emoment}.

\subsection{A polynomial with negative scale projection}

\begin{lemma}\label{dim:negative}
For every $k\ge2$ and $n>N(k)$, there is a polynomial of degree
$J$ in \eqref{nc:degree} such that
\begin{equation}\label{nc:profile-p}
 P(z)=\sum_{i=0}^J p_i z^i,\qquad
 p_0=1,\qquad p_1<0,\qquad E_0(P)<0.
\end{equation}
\end{lemma}

\begin{proof}
We start with $z=|y'|^2/2$. In the four ranges of
\eqref{nc:degree} we use the following polynomials, dividing by
the constant term only at the end.
\begin{equation}\label{nc:trials}
 \begin{array}{c|l}
 J & P(z)\\ \hline
 4 & 4500-3600z+850z^2-63z^3+z^4\\
 3 & 90-70z+16z^2-z^3\\
 2 & 25-18z+3z^2\\
 1 & 13-7z
 \end{array}
\end{equation}
For fixed $n$ and $z$, the matrix in \eqref{nc:Emoment} is
affine in $k$. Thus, by \eqref{eq:tt-energy} and
\eqref{nc:inequalities}, it suffices to check $E_0(P)<0$ at the
two endpoints of $1\le k\le n/2-d$. We allow real $k$ here only
in the matrix formula. At $n=63$ we check the transverse case
up to $k=26$ and treat $k=27$ separately.

One way to find the coefficients is to fix $p_0=1$ at the
smallest dimension in each column of \eqref{nc:degree} and
take the upper endpoint in $k$. The equations for a stationary
value of \eqref{eq:tt-energy} are
\[
 \sum_{j=1}^J M_{ij}p_j=-M_{i0},\qquad 1\le i\le J.
\]
For instance, at $n=35$ and $k=23/2$ these give
$(p_1,p_2)\approx(-0.7195,0.1194)$, suggesting $(-18/25,3/25)$.
We check the integer coefficients in \eqref{nc:trials} directly.

\smallskip
\noindent\textit{Grouping by degree.}
In \eqref{nc:Emoment} all denominators depend on $i,j$ only
through $s=i+j$. We therefore set
\[
 A_s:=\sum_{i+j=s}p_i p_j,\qquad
 B_s:=\sum_{i+j=s}ij p_i p_j,\qquad
 C_s:=\sum_{i+j=s}i(i-1)j(j-1)p_i p_j .
\]
These are the coefficients of $z^s$ in $P^2,(zP')^2$ and
$(z^2P'')^2$, respectively. Since $a=(n+1)/2$ and $c=n-2$,
\[
 7-\frac{2(a+1)}c=\frac{6n-17}{c},\qquad
 2(1-1/c)=\frac{2(n-3)}{c}.
\]
Grouping $p_i p_j M_{ij}$ by $i+j=s$ in \eqref{eq:tt-energy}
and using \eqref{nc:Emoment}, we get
\begin{equation}\label{nc:group}
 \begin{aligned}
 E_0(P)&=\sum_{s=0}^{2J}\mu_s R_s,\qquad
 \frac{R_s}{s+2}:=A_s+\frac{B_s}{a+s}\\
 &\qquad+\frac{k-1}{b-1-s}\left(3A_s+\frac{(6n-17)B_s}{c(a+s)}
      +\frac{2(n-3)C_s}{c(a+s)(a+s-1)}\right).
 \end{aligned}
\end{equation}

\smallskip
\noindent\textit{Dimensions $27\le n\le34$.}
Here $J=4$ or $3$. To evaluate \eqref{nc:group} without computing
the moments separately, start with $H_{2J+1}:=0$ and set
\[
 H_s:=R_s+\frac{a+1+s}{b-1-s}H_{s+1},
 \qquad s=2J,2J-1,\ldots,0 .
\]
Indeed, $\mu_s H_s-\mu_{s+1}H_{s+1}=\mu_s R_s$ by
\eqref{nc:recursion}, so $E_0(P)=H_0$.
Squaring $P$, $zP'$ and $z^2P''$ for the first two polynomials
in \eqref{nc:trials} gives
\[
 \begin{array}{c|rrr|rrr}
 &\multicolumn{3}{c|}{J=4}&\multicolumn{3}{c}{J=3}\\
 s&A_s&B_s&C_s&A_s&B_s&C_s\\ \hline
 0&20250000&0&0&8100&0&0\\
 1&-32400000&0&0&-12600&0&0\\
 2&20610000&12960000&0&7780&4900&0\\
 3&-6687000&-12240000&0&-2420&-4480&0\\
 4&1185100&4250800&2890000&396&1444&1024\\
 5&-114300&-671400&-1285200&-32&-192&-384\\
 6&5669&49321&183684&1&9&36\\
 7&-126&-1512&-9072&&&\\
 8&1&16&144&&&
 \end{array}
\]
For example, at $n=27$ and $k=7/2$ we have $(a,b,c)=(14,21/2,25)$.
The last two rows give
\[
 H_8=\frac{34084}{231},\qquad
 H_7=-\frac{1164456}{125}+\frac{44}{5}H_8
     =-\frac{21045176}{2625}.
\]
Continuing gives $H_0=-206426620352/8083075$.
For $J=3$, at $n=29$ and $k=13/2$ we obtain
$H_6=2336/35$, $H_5=-1162816/1045$ and
$H_0=-1610436496/78567489$.
The same recurrence gives the following values of
$\lfloor-H_0\rfloor$ at the two endpoints.
\[
 \begin{array}{c|rrrrrrrr}
 n &27&28&29&30&31&32&33&34\\ \hline
 k=1 &397649&450334&169&186&199&210&220&229\\
 k=n/2-d &25538&303147&20&158&249&316&369&415
 \end{array}
\]

All entries are positive, so $E_0(P)=H_0<0$ throughout this range.

\smallskip
\noindent\textit{Dimensions $35\le n\le62$ and $n\ge64$.}
Here $J=2$ and $J=1$, respectively. We clear the denominators
in \eqref{nc:group} and check the sign of the resulting polynomial
in $n$. By \eqref{nc:recursion},
\[
 \mu_s=\prod_{m=1}^s\frac{n+1+2m}{n-6-2m}.
\]
The common denominator
$D:=(n-2)\prod_{m=0}^{2J}(n-8-2m)$ is positive by
\eqref{nc:inequalities}.
In the terms involving $B_s$ or $C_s$ in \eqref{nc:group},
division by $a+s$ cancels the last numerator in $\mu_s$
and leaves a factor $2$. Division by $a+s-1$ does the same
for the preceding one. The factor $b-1-s=(n-8-2s)/2$
accounts for the next denominator after those of $\mu_s$.
For $J=2$ the coefficients are
\[
 \begin{array}{c|rrrrr}
 s&0&1&2&3&4\\ \hline
 A_s&625&-900&474&-108&9\\
 B_s&0&0&324&-216&36\\
 C_s&0&0&0&0&36
 \end{array}
\]
For instance, the last column gives
\begin{align*}
 \frac{D\mu_4R_4}{54(n+3)(n+5)}
 &=(n-2)(n-16)(n+7)(n+17)\\
 &\quad+2(k-1)\big(3(n-2)(n+7)(n+9)\\
 &\hspace{34mm}{}+8(6n-17)(n+7)+32(n-3)\big).
\end{align*}
Adding all five terms and putting $x:=n-35$, we obtain
for $-D E_0(P)$ at $k=1$ and $k=n/2-6$, respectively,
\begin{align*}
 &2(x+19)(x+33)(20x^4+2004x^3+48616x^2+722574x+2726451),\\
 &4\big(40x^6+5728x^5+274964x^4+6388082x^3\\
 &\hspace{40mm}{}+89898276x^2+669089601x+121709763\big).
\end{align*}
For $J=1$ the three rows $(A_s),(B_s),(C_s)$ are
$(169,-182,49)$, $(0,0,49)$ and $(0,0,0)$. With $x:=n-64$,
the values of $-DE_0(P)$ at $k=1$ and $k=n/2-4$ are
\begin{align*}
 &2(x+52)(x+62)(6x^2+919x+10472),\\
 &4(12x^4+3125x^3+242228x^2+5944976x+4903448).
\end{align*}
All four expressions are positive for $x\ge0$.

\smallskip
\noindent\textit{Dimension $n=63$.}
Here $J=1$ and $k\le27$. For either choice of $z$,
\eqref{nc:recursion} and \eqref{nc:Emoment} give
\begin{align*}
 M_{00}&=2\left(1+\frac{3(k-1)}{b-1}\right),\\
 M_{01}&=\frac{3(a+1)}{b-1}\left(1+\frac{3(k-1)}{b-2}\right),\\
 M_{11}&=\frac{4(a+1)}{(b-1)(b-2)}
 \left(a+3+\frac{k-1}{b-3}\left(3a+13-\frac{2(a+1)}{c}\right)\right).
\end{align*}
We have $b=57/2$ and $c=61$. To see why the choice of $z$ matters
at $k=27$, first take $z=|y'|^2/2$. Then $a=32$ and
\[
 M_{00}=\frac{422}{55},\qquad
 M_{01}=\frac{3762}{265},\qquad M_{11}=\frac{7219216}{274805}.
\]
Here $M_{00}M_{11}-M_{01}^2=25774948/801056575>0$.
Since $M_{00}>0$, no linear polynomial gives a negative direction
for this radius. Taking $z=|y|^2/2$ changes $a$ to $65/2$ and gives
\[
 M_{01}=\frac{3819}{265},\qquad M_{11}=\frac{1486060}{54961},\qquad
 M_{00}M_{11}-M_{01}^2=-\frac{182278927}{801056575}.
\]
In fact, the same polynomial works for the new radius.
Using $E_0(13-7z)=169M_{00}-182M_{01}+49M_{11}$ we obtain
\[
 E_0(13-7z)=
 \begin{cases}
 -1738/265 & k=1,\quad z=|y'|^2/2,\\
 -112866/3022855 & k=26,\quad z=|y'|^2/2,\\
 -3886308/3022855 & k=27,\quad z=|y|^2/2 .
 \end{cases}
\]
By affinity in $k$, the first two values give negativity for
$2\le k\le26$. The last gives negativity for $k=27$.
Since $E_0$ is quadratic, dividing each polynomial in
\eqref{nc:trials} by its positive constant term gives
\eqref{nc:profile-p}.
\end{proof}

\subsection{The signs of the two projections}\label{nc:algebra}

We vary the scale by replacing $P(z)$ with $P(\alpha z)$.
We need $E_0$ to change sign and $E_1$ to stay positive over
the same interval of $\alpha$.

\begin{lemma}\label{nc:sign}
Let $P$ be the polynomial in \eqref{nc:trials} divided by its
constant term. Set $P_\alpha(z):=P(\alpha z)$. There exists
$0<\alpha_-<1$ such that
\begin{align}
 E_0(P_{\alpha_-})&>0>E_0(P_1),\label{nc:signs}\\
 E_1(P_\alpha)&>0\qquad(0\le\alpha\le1).\label{nc:sign1}
\end{align}
\end{lemma}

\begin{proof}
By the proof of Lemma~\ref{dim:negative}, $E_0(P_1)<0$. Since $P_0=1$,
\eqref{eq:tt-energy} and \eqref{nc:Emoment} give
$E_0(P_0)=M_{00}>0$. Thus \eqref{nc:signs} holds for all
sufficiently small $\alpha_->0$.

\smallskip
\noindent\textit{The translation projection of a monomial.}
By \eqref{nc:E1} and \eqref{nc:newton}, $E_1$ is the derivative
of a quadratic form in a fixed direction, so it is linear.
Put $\mathcal L_i:=E_1(z^i)$. Since $A$ is independent of $y_n$,
$\mathcal X_1Y=A$ and $\Delta_I Y=y_n\Delta_I A+2\partial_{y_n}A=0$.
Thus $T(Y)=\tfrac32 BY$ by \eqref{nc:TK} and the homogeneity of $Y$.
In differentiating \eqref{nc:newton} at $Az^i$ in the direction $Y$,
we use \eqref{dim:monomial-T} and $B\Phi_1=y_n$ to get
\begin{align*}
 \tr(T(Az^i)\mathcal X_1Y)&=B|A|^2 z^i V_i,\\
 \tr(T(Y)\mathcal X_1(Az^i))&=\tfrac32 B|A|^2 y_n\partial_{y_n}(z^i),\\
 2\Phi_1\tr(T(Az^i)T(Y))&=3B|A|^2y_n^2 z^i V_i .
\end{align*}
Substitution in \eqref{nc:E1} gives
\begin{equation}\label{nc:translation-pair}
 \mathcal L_i=
 \left[z^i(1+3(k-1)y_n^2)V_i+\tfrac32 y_n\partial_{y_n}(z^i)\right].
\end{equation}

We estimate the ratios of successive $\mathcal L_i$ to control
the negative coefficients in \eqref{nc:trials}.

\smallskip
\noindent\textit{The transverse case.}
Here $\partial_{y_n}(z^i)=0$ and
$[z^iV_i]=\mu_i$ by \eqref{nc:linear-moment} with $j=0$.
Applying \eqref{nc:axial-moment} to each term of $z^i V_i$
gives $[y_n^2z^iV_i]=\mu_i/(b-1-i)$. Hence
\begin{equation}\label{nc:positive-weight}
 \mathcal L_i=\mu_i\left(1+\frac{3(k-1)}{b-1-i}\right)>0 .
\end{equation}
By \eqref{nc:recursion}, for $i<J$,
\[
 \frac{a+1+i}{b-1-i}
 \le\frac{\mathcal L_{i+1}}{\mathcal L_i}
 =\frac{a+1+i}{b-2-i}
   \frac{b-2-i+3(k-1)}{b-1-i+3(k-1)}
 \le\frac{a+1+i}{b-2-i}.
\]
For $J\ge2$ this gives
\[
 \frac{\mathcal L_1}{\mathcal L_0}
 \le\frac{a+1}{b-2}<\frac{a+2}{b-2}
 \le\frac{\mathcal L_2}{\mathcal L_1}.
\]
Since $a=b+7/2$ and $b\ge21/2$, we also obtain
\begin{equation}\label{nc:two-ratios}
 \frac{\mathcal L_1}{\mathcal L_0}\le\frac{30}{17}<\frac95,\qquad
 \frac{\mathcal L_3}{\mathcal L_2}\le\frac{34}{13}<\frac83\quad(J\ge3).
\end{equation}

\smallskip
\noindent\textit{The full radial case.}
For $(k,n)=(27,63)$, we have $J=1$ and $\partial_{y_n}z=y_n$. Apply \eqref{nc:axial-moment}
with $(s,m)=(0,0)$, $(1,1)$ and $(1,0)$ in turn.
By \eqref{nc:recursion} and \eqref{nc:replacement} we obtain
\[
 [y_n^2]=\frac1{b-1},\qquad
 [y_n^2 B/c]=\frac1{(b-1)(b-2)},\qquad
 [y_n^2 z]=\frac{\mu_1}{b-2}+[y_n^2 B/c].
\]
Since $zV_1=2z-(a+1)B/c$ and $\mu_1=(a+1)/(b-1)$, we get
\[
 [y_n^2zV_1]=\frac{2\mu_1}{b-2}-(a-1)[y_n^2 B/c]
 =\frac{a+3}{(b-1)(b-2)} .
\]
Thus \eqref{nc:translation-pair} gives
\begin{align*}
 \mathcal L_0&=1+\frac{3(k-1)}{b-1}=\frac{211}{55},\\
 \mathcal L_1&=\mu_1+\frac{3}{2(b-1)}
      +\frac{3(k-1)(a+3)}{(b-1)(b-2)}=\frac{14786}{2915}.
\end{align*}
Hence $\mathcal L_1/\mathcal L_0=14786/11183<9/5$ also in this case.

\smallskip
\noindent\textit{The sign on the scale interval.}
Write $E_1(P_\alpha)=\sum_{i=0}^J p_i\alpha^i\mathcal L_i$
and put $x:=\alpha\mathcal L_1/\mathcal L_0$.
Then $0\le x\le9/5$ in both cases. For $J\ge2$ the ratio bounds
give $\alpha^2\mathcal L_2/\mathcal L_0\ge x^2$.
For $J\ge3$ we first combine the quadratic and cubic terms.
For example, when $J=4$, \eqref{nc:two-ratios} gives
\[
 \frac{850\alpha^2\mathcal L_2-63\alpha^3\mathcal L_3}{\mathcal L_0}
 \ge\left(850-63\cdot\frac83\right)
       \frac{\alpha^2\mathcal L_2}{\mathcal L_0}\ge682x^2 .
\]
For $J=3$ the same calculation gives $16-8/3=40/3$ in place
of $682$. Dropping the nonnegative quartic term when $J=4$
and dividing by the constant terms in \eqref{nc:trials}, we obtain
\[
 \frac{E_1(P_\alpha)}{\mathcal L_0}\ge
 \begin{cases}
 (4500-3600x+682x^2)/4500 & J=4,\\
 (90-70x+(40/3)x^2)/90 & J=3,\\
 (25-18x+3x^2)/25 & J=2,\\
 (13-7x)/13 & J=1.
 \end{cases}
\]
Each expression is decreasing on $[0,9/5]$. At $9/5$ their
values are $319/6250$, $2/25$, $58/625$ and $2/65$, respectively.
This proves \eqref{nc:sign1}.
\end{proof}

\section{The background metric and the radial solution}\label{nc:background}

Fix $P$ and $\alpha_-$ as in Lemma~\ref{nc:sign}.
We construct a single smooth $k$-admissible metric $h$ on
$\mathbb S^n$ and a family of approximate solutions in $[h]$.
The scale and the center will vary independently of $h$.
By \eqref{intro:Fk} and \eqref{intro:normalization}, we may work with
\begin{equation}\label{nc:target}
 F_k(g^{-1}A_g)=1,\qquad \lambda(g^{-1}A_g)\in\Gamma_k .
\end{equation}

\subsection{The size of the perturbation}

Recall the degree $d=2J+2$ in \eqref{nc:degree}. Set
\begin{equation}\label{nc:amplitude}
 s:=n-2k,\qquad \eta:=\frac{s}{k},\qquad
 \nu:=\frac{s}{2}\ge d .
\end{equation}
The inequality $\nu\ge d$ follows from \eqref{nc:inequalities}.
At scale $\lambda_j\to0$, the mass of the radial solution will be
of order $\lambda_j^s$ by \eqref{nc:mass-param}. The linear term
in the metric perturbation vanishes by Lemma~\ref{nc:cancellation}.
We therefore choose the size $\Lambda\lambda_j^\nu$, with $\Lambda$
a large constant, so that the quadratic term has order $\lambda_j^s$.

For the polynomial in \eqref{nc:profile-p}, homogeneity gives
\[
 A(\lambda_j y')z_\perp(\lambda_j y)^i
 =\lambda_j^{2+2i}A(y')z_\perp(y)^i .
\]
Thus the corresponding coefficient in the original coordinates
is proportional to $\lambda_j^{\nu-2-2i}$. The smallest exponent
is $\nu-d$. If $\nu=d$, the leading coefficient is independent
of $j$. We will see why cutting off this term near each center
would destroy smoothness.

We use the same exponent $\nu$ for both choices in \eqref{nc:variables}.
For $k=2$, $n\ge27$ and $d\le10$, so
\begin{equation}\label{nc:gain}
 \nu=\eta=\frac{n-4}{2}\ge\frac{23}{2},\qquad
 \nu-d\ge\frac32 .
\end{equation}
The factor $\lambda_j^{\nu-d}$ will give the extra decay needed
in \eqref{nc:near-ratio}.

We write $X\lesssim Y$ for $X\le CY$ and $X\asymp Y$ if
$X\lesssim Y$ and $Y\lesssim X$. The constants are independent
of $j$ and may depend on $n,k$ and the fixed parameter intervals.

\subsection{The background metric}

Fix stereographic coordinates $X=(X',S)$ on the unit sphere.
The round metric is $4(1+|X|^2)^{-2}I$ and the antipodal map is
$X\mapsto-X/|X|^2$. We identify a metric in these coordinates
with its matrix. In particular $\exp\mathcal H$ denotes the matrix exponential.
We use the quadratic tensor $A(X')$ in \eqref{nc:A}.
For $j\ge j_0$ put
\begin{equation}\label{nc:spacing}
 s_j:=2^{-j},\qquad \lambda_j:=e^{-j^2},\qquad
 d_j:=\begin{cases}
 s_j/32 & \text{in the transverse case},\\
 \lambda_j & \text{in the full radial case}.
 \end{cases}
\end{equation}
We will move the center from $s_j e_n$ along the last axis
by at most $d_j/2$. In both cases we use cutoffs supported in
$|S-s_j|<s_j/32$. These intervals are disjoint since
$s_{j+1}=s_j/2$.

Write $P(z)=\sum_{i=0}^J p_i z^i$ with $p_0=1$ as in
\eqref{nc:profile-p}. Near $s_j e_n$ we multiply $A(X')$ by
\begin{equation}\label{nc:axisdata}
 F_j(X):=\lambda_j^{\nu-2}
 \left[
 P\left(\frac{z_\perp(X)}{\lambda_j^2}\right)
 +\frac{p_1}{2}\left(\frac{S-s_j}{d_j}\right)^2
 \right].
\end{equation}
The last term supplies the dependence on the center in the
translation projection. To see its effect at $X=s_j e_n+\lambda_j y$,
write $(S-s_j)/d_j=(\lambda_j/d_j)y_n$. In the transverse case
$\lambda_j/d_j\to0$. In the full radial case $d_j=\lambda_j$ and
$J=1$ by \eqref{nc:variables} and \eqref{nc:degree}. Hence
\[
 P\left(\frac{z_\perp(X)}{\lambda_j^2}\right)
 +\frac{p_1}{2}\left(\frac{S-s_j}{\lambda_j}\right)^2
 =P\left(\frac{|X-s_je_n|^2}{2\lambda_j^2}\right).
\]

To join the polynomials in \eqref{nc:axisdata} smoothly, we separate
the terms whose coefficients do not decay as $j\to\infty$.
The coefficient of $z_\perp^i$ is $p_i\lambda_j^{\nu-2-2i}$.
Its exponent vanishes only when $i=J$ and $\nu=d$. Set
\[
 F_\infty(X'):=\begin{cases}
 p_J z_\perp(X)^J & \nu=d,\\
 0 & \nu>d .
 \end{cases}
\]
Suppose $\nu=d$. By \eqref{nc:A},
$A_{11}(v e_2)=v^2$, so
\[
 \left.\partial_v^d\big(A_{11}(v e_2)F_j(v e_2,S)\big)\right|_{v=0}
 =2^{-J}d!\,p_J\ne0.
\]
Cutting off this term on disjoint shrinking intervals in $S$
would give the displayed value at $S=s_j$ and zero between
the intervals. The derivative would be discontinuous at the origin.

Let $\chi_0$ be smooth, supported in $(-1,1)$ and equal to one
on $[-3/4,3/4]$. Put
\begin{equation}\label{nc:ax-data}
 F(X):=F_\infty(X')+\sum_{j\ge j_0}
 \chi_0\left(\frac{32(S-s_j)}{s_j}\right)
 \big(F_j(X)-F_\infty(X')\big).
\end{equation}
Since the supports are disjoint, $F=F_j$ for $|S-s_j|\le3s_j/128$.

We verify smoothness across $S=0$. Each remaining exponent
$\nu-2-2i$ in $F_j-F_\infty$ is a positive multiple of $1/2$.
For $d_j=s_j/32$, $(S-s_j)/d_j$ is bounded on the support
and each $S$-derivative contributes at most a factor $C/s_j$.
For $d_j=\lambda_j$ we have $(k,n)=(27,63)$ and
$\nu=9/2$, so
\[
 \lambda_j^{\nu-2}\frac{(S-s_j)^2}{d_j^2}
 =\lambda_j^{1/2}(S-s_j)^2 .
\]
Thus the derivatives of order $m$ of the $j$th summand in
\eqref{nc:ax-data} on $|X|\le1$ are bounded by
\[
 C_m\lambda_j^{1/2}s_j^{-m}=C_m e^{-j^2/2}2^{jm}.
\]
These bounds are summable for every $m$. Differentiation term
by term shows that $F-F_\infty$ is smooth and vanishes to
infinite order at $S=0$, since each summand vanishes near that
hyperplane.

Let $\chi$ be a smooth cutoff equal to one on $[0,1/2]$ and zero
on $[1,\infty)$. For $\Lambda\ge1$ and small $R>0$, set
\begin{equation}\label{nc:critH}
 \begin{aligned}
 h&:=4(1+|X|^2)^{-2}\exp \mathcal H_*(X),\\
 \mathcal H_*(X)&:=\Lambda\chi(|X|/R)A(X')F(X)
 \end{aligned}
\end{equation}
on $|X|<R$. Extend to the opposite ball by antipodal symmetry and
use the round metric elsewhere. If $\nu=d$, the term with
constant coefficient $p_J$ has $C^m$ norm bounded by
$C_m\Lambda R^{d-m}$ for $0\le m\le3$.
For fixed $\Lambda$, first choose $R$ small, then $j_0$ large
with $s_{j_0}<R/8$. The summable bounds above make the terms
involving $F-F_\infty$ arbitrarily small in $C^2$ for fixed $R$.
Thus $h$ can be taken arbitrarily close in $C^2$ to the unit
round metric. Its Schouten endomorphism is then close to $I/2$,
so $h$ is $k$-admissible by openness of $\Gamma_k$.

Moreover, $A(X')F_\infty(X')$ is either zero
or homogeneous of degree $d\ge4$. Together with the flatness of
$F-F_\infty$ at $S=0$, this gives
\[
 D^m\mathcal H_*(0)=0\quad(0\le m\le3),\qquad
 \mathcal W_h(0)=\nabla_h\mathcal W_h(0)=0 .
\]
Indeed $h$ and the round metric have the same derivatives through
order three at the origin.

We next show that the Weyl tensor is nonzero at each $s_j e_n$.
There $\mathcal H_*=D\mathcal H_*=0$ and the quadratic part
of $\exp\mathcal H_*-I$ is $\Lambda p_0\lambda_j^{\nu-2}A(X')$.
Since the first derivatives of $\exp\mathcal H_*$ vanish, its
curvature at this point is given exactly by the linearization at $I$
applied to this quadratic part. By \eqref{nc:ricci-var}, its
Ricci tensor vanishes there because $A$ is divergence free,
trace free and harmonic.
For $i\ne m$, with no summation, \eqref{nc:A} gives
\[
 \partial_i\partial_m A_{im}
 -\tfrac12(\partial_i^2 A_{mm}+\partial_m^2 A_{ii})
 =-c_{im}-2c_{im}=-3c_{im}.
\]
Thus the curvature component in the $12$-plane has absolute value
$3\Lambda|p_0|\lambda_j^{\nu-2}$. It agrees with the corresponding
Weyl component since the Ricci tensor vanishes.
Multiplication by the round conformal factor preserves the
nonvanishing of the Weyl tensor, so $h$ is not locally conformally flat.

\subsection{Moving the center along the axis}

We now vary the center while keeping the metric \eqref{nc:critH} fixed.
For $|b_1|\le b_0\le1/2$ take the center $X=a_j e_n$, where
\begin{equation}\label{nc:center}
 a_j:=s_j-d_j b_1 .
\end{equation}
Since $p_1<0$, this sign makes the coefficient of the leading
odd term positive for $b_1>0$ in \eqref{nc:Hcrit-odd}.
We rotate the sphere so that the origin in the new stereographic
coordinates $x$ corresponds to $X=a_j e_n$.

Writing $x=(x',x_n)$, we claim that
\begin{equation}\label{nc:axischart}
 X-a_j e_n=\Omega_j(x)(x-a_j|x|^2e_n),\qquad
 \Omega_j(x):=\frac{1+a_j^2}{1-2a_jx_n+a_j^2|x|^2}.
\end{equation}
Indeed, in the inverse stereographic projection
\[
 x\longmapsto\frac{(2x',2x_n,1-|x|^2)}{1+|x|^2},
\]
rotate the last two components by the matrix
\[
 \frac1{1+a_j^2}
 \begin{pmatrix}1-a_j^2&2a_j\\ -2a_j&1-a_j^2\end{pmatrix}.
\]
Dividing the first $n$ components by one plus the last component
gives \eqref{nc:axischart}. In particular,
$1+|X|^2=\Omega_j(x)(1+|x|^2)$. Since the rotation preserves
the round metric, we have
\[
 \frac{(D_xX)^{\mathsf T}D_xX}{(1+|X|^2)^2}
   =\frac{I}{(1+|x|^2)^2}.
\]
Thus $D_xX=\Omega_j(x)O$ with $O$ orthogonal. Pulling back
\eqref{nc:critH} gives
\[
 h=4(1+|x|^2)^{-2}\exp\mathcal H,\qquad
 \mathcal H(x)=O^{\mathsf T}\mathcal H_*(X)O
\]
on the first ball. To compute the conjugation, take
$v\perp x',e_n$. Formula \eqref{nc:axischart} gives
$D_v\Omega_j=0$ and $D_vX=\Omega_j v$, so $Ov=v$.
By \eqref{nc:A}, $A(x')$ annihilates $x'$ and $e_n$.
Its image lies in their orthogonal complement, on which $O$
acts as the identity. Using $X'=\Omega_j x'$ and the homogeneity
of $A$, we get
\[
 O^{\mathsf T}A(X')O=\Omega_j^2 A(x'),\qquad
 \mathcal H(x)=\Lambda\chi(|X|/R)\Omega_j^2 F(X) A(x').
\]
The scalar factor depends only on $|x'|^2,x_n$. On the opposite ball
use $\bar X=-X/|X|^2$. By \eqref{nc:axischart},
\[
 \bar X'=-\frac{1+a_j^2}{|x|^2+2a_jx_n+a_j^2}x'.
\]
The orthogonal part of $D_x\bar X$ acts by $-I$ on the same
complement, so the two signs cancel in the conjugation.
Thus in both charts
\begin{equation}\label{nc:tt}
 \mathcal H=\varphi(|x'|^2,x_n)A(x'),\qquad
 \mathcal H x=0,\quad \tr \mathcal H=0,\quad \operatorname{div}_I \mathcal H=0.
\end{equation}
For the last identity, the extra term in the divergence is
$A(x')D\varphi=0$ since $D\varphi$ is a linear combination of
$x'$ and $e_n$. In particular, $\beta:=\exp\mathcal H$ satisfies
$\beta x=x$ and $\det\beta=e^{\tr\mathcal H}=1$. Hence in polar
coordinates $\beta_{rr}=1$, $\beta_{r\theta}=0$ and the volume
density is Euclidean. These identities give the cancellation
in Lemma~\ref{nc:cancellation}.

The background is invariant under each reflection of the first
$n-1$ coordinates. We impose the same symmetries on the conformal
factor. Among the first spherical harmonics $x_i/|x|$,
only $x_n/|x|$ has all these symmetries.

\subsection{The radial solution on the cylinder}\label{nc:radial}

We first solve \eqref{nc:target} on the round cylinder, using
the first integral of Chang, Han and Yang~\cite{lit34-chy}.
The length of the resulting neck determines the scale at which
we attach the two round caps.

\smallskip
\noindent\textit{The radial equation.}
Set $r:=|x|$, $\tau:=\log r$ and $\theta:=x/r$. We center the
cylinder at $r=1$. A prime denotes differentiation with respect
to $\tau$, so $\partial_\tau=r\partial_r$.
Let $\gamma_{\mathrm{rd}}$ be the unit round metric on $\mathbb S^{n-1}$
and $\Delta_\theta$ its Laplacian.
For the product metric $g_c:=r^{-2}I=d\tau^2+\gamma_{\mathrm{rd}}$,
\eqref{intro:schouten} gives $A_{g_c}=(-d\tau^2+\gamma_{\mathrm{rd}})/2$.
Set $q:=(1-(\zeta')^2)/2$ for a radial function $\zeta(\tau)$.
In a $g_c$-orthonormal frame, \eqref{inner:conformal} gives
\[
 W_{g_c}[-\zeta]=\operatorname{diag}(\zeta''-q,q,\ldots,q)
\]
since $\nabla^2_{g_c}\zeta=\zeta''d\tau^2$.
By \eqref{inner:raise}, the endomorphism for $e^{-2\zeta}g_c$
is $e^{2\zeta}W_{g_c}[-\zeta]$. Expanding \eqref{nc:target}
along the radial entry gives
\[
 \binom{n-1}{k-1}q^{k-1}(\zeta''-q)+\binom{n-1}k q^k
 =\binom nk e^{-2k\zeta}.
\]
Divide by $\binom{n-1}{k-1}$ and use $n/k=2+\eta$.
The equation and its first integral are
\begin{align}
 q^{k-1}(\zeta''+\eta q)&=(2+\eta)e^{-2k\zeta},\label{nc:ode}\\
 {\mathfrak m}&=e^{-s\zeta}(q^k-e^{-2k\zeta}).\label{nc:mass}
\end{align}
Indeed, $q'=-\zeta'\zeta''$ and $s=k\eta$ give
\[
 \big(e^{-s\zeta}(q^k-e^{-2k\zeta})\big)'
 =-k\zeta'e^{-s\zeta}
 \left(q^{k-1}(\zeta''+\eta q)-(2+\eta)e^{-2k\zeta}\right)=0.
\]

\smallskip
\noindent\textit{The mass and the scale.}
For $\alpha\in[\alpha_-,1]$ we choose the mass $\mathfrak m$ so
that the bubble scale is asymptotic to $\lambda_j\sqrt\alpha$.
Set $\lambda:=\lambda_j$, $\varepsilon:=\Lambda\lambda^\nu$ and
\begin{equation}\label{nc:mass-param}
 {\mathfrak m}=2^{s+k}\lambda^s\alpha^{s/2}.
\end{equation}
Thus \eqref{nc:amplitude} gives
\begin{equation}\label{nc:mratio}
 \frac{\mathfrak m}{\varepsilon^2}
 =\frac{2^{s+k}\alpha^{s/2}}{\Lambda^2}\le C\Lambda^{-2}.
\end{equation}
By \eqref{nc:mass}, $q$ on the positive branch is a function
of $\zeta$, given by
\[
 q(u)=(e^{-2ku}+\mathfrak m e^{su})^{1/k}.
\]
The turning points satisfy $q(u)=1/2$. The function $q^k$ is
strictly convex and tends to infinity at both ends. At any fixed
$u>(\log 2)/2$ it is less than $2^{-k}$ for small $\mathfrak m$.
Hence the equation has exactly two simple roots $\zeta_-<\zeta_+$.
Differentiation and \eqref{nc:ode} give
\[
 q_u(u)=\eta q(u)-(2+\eta)e^{-2ku}q(u)^{1-k},\qquad
 \zeta''=-q_u(\zeta).
\]
On this orbit $q>0$, so \eqref{nc:ode} is a smooth second
order equation in $\zeta,\zeta'$. At the two simple roots,
$q_u(\zeta_-)<0<q_u(\zeta_+)$. Hence the solution with data
$(\zeta_-,0)$ first increases and has no critical point before
reaching $\zeta_+$. Near either endpoint $1-2q(u)$ is comparable
to $|u-\zeta_\pm|$, so each endpoint is reached in finite time.
Uniqueness and invariance under reversal of $\tau$ give a smooth
even extension across each turning point. These periodic radial
solutions are the Delaunay metrics of \cite{lit34-chy,ms}. On the increasing
arc $\zeta'=\sqrt{1-2q(\zeta)}$. We place its endpoints at
$\tau=-T$ and $\tau=0$ and put
\begin{equation}\label{nc:ell}
 T:=\int_{\zeta_-}^{\zeta_+}\frac{du}{\sqrt{1-2q(u)}},\quad
 \ell:=e^{-T}/\sqrt2,\quad y:=x/\ell,\quad t:=|y|.
\end{equation}
Here $r=\ell t$, so $\partial_\tau=t\partial_t$ and
$t=\sqrt2$ at $\tau=-T$. We claim that, uniformly for
$\alpha_-\le\alpha\le1$,
\begin{equation}\label{nc:period}
 T=-s^{-1}\log {\mathfrak m}+(1/2+k/s)\log2+o(1),\qquad
 \ell/\lambda\longrightarrow\sqrt\alpha .
\end{equation}
At the smaller root, the implicit function theorem applied to
$e^{-2ku}+\mathfrak m e^{su}=2^{-k}$ gives
$\zeta_-=(\log2)/2+O(\mathfrak m)$. At the larger root, write
$u=-(\log\mathfrak m+k\log2)/s+v$. The equation becomes
\[
 (2^k\mathfrak m)^{2k/s}e^{-2kv}+2^{-k}e^{sv}=2^{-k}.
\]
Applying the implicit function theorem at $v=0$ with parameter
$(2^k\mathfrak m)^{2k/s}$ gives $v=O(\mathfrak m^{2k/s})$ and
$\zeta_+=-(\log\mathfrak m+k\log2)/s+o(1)$.

To evaluate $T-(\zeta_+-\zeta_-)$, measure the distance $u$
from either endpoint. The formula for $q^k$ gives, for fixed $u\ge0$,
\[
 2q(\zeta_-+u)\longrightarrow e^{-2u},\qquad
 2q(\zeta_+-u)\longrightarrow e^{-\eta u}.
\]
Moreover,
\[
 \frac{d}{d\zeta}\log q(\zeta)
 =\eta-\frac{2+\eta}{1+\mathfrak m e^{n\zeta}},
\]
so the two endpoint derivatives of $q$ tend to $-1$ and $\eta/2$.
Hence $(1-2q)^{-1/2}-1\le C u^{-1/2}$ near either end, uniformly
for small $\mathfrak m$. Away from the ends $q$ stays uniformly
below $1/2$ by convexity of $q^k$. There the same integrand is
bounded by
$C(e^{-2(\zeta-\zeta_-)}+e^{-\eta(\zeta_+-\zeta)})$,
using $q\le e^{-2\zeta}+{\mathfrak m}^{1/k}e^{\eta\zeta}$.
For $\beta=2,\eta$ the substitution $z=\sqrt{1-e^{-\beta u}}$ gives
\[
 \int_0^\infty\left(\frac1{\sqrt{1-e^{-\beta u}}}-1\right)du
 =\frac2\beta\int_0^1\frac{dz}{1+z}=\frac{2\log2}{\beta}.
\]
Split the integral at the midpoint and apply dominated convergence
on each side. This gives
\[
 T=\zeta_+-\zeta_-+\left(1+\frac2\eta\right)\log2+o(1).
\]
Substituting the two endpoints yields \eqref{nc:period}. In particular,
\[
 \ell=2^{-1-k/s}\mathfrak m^{1/s}(1+o(1))
     =\lambda\sqrt\alpha\,(1+o(1)).
\]
The error is uniform since $\alpha_-\le\alpha\le1$ and
$\mathfrak m\to0$ uniformly by \eqref{nc:mass-param}.

\smallskip
\noindent\textit{The round caps.}
We replace the part $\tau<-T$ by a cap smooth at $x=0$.
Indeed $g_c=t^{-2}|dy|^2$, so $e^{-2\zeta}g_c=g_*$ for
$\zeta=\log(B/t)$, with $B$ as in \eqref{12141603}.
In the variable $v:=\tau+T$ we have $t=\sqrt2 e^v$, and hence
\[
 \log(B/t)=\log(\sqrt2\cosh v),\qquad
 \partial_v\log(B/t)=\tanh v,\qquad
 q=\frac1{2\cosh^2v}.
\]
At $v=0$ both derivatives vanish and the values differ by
$\zeta_- -(\log 2)/2=O(\mathfrak m)$. On $[-1,L]$ the round
value of $q$ is bounded away from zero for each fixed $L>0$.
Thus the right-hand side of the equation for $\zeta''$ is smooth
near the round solution. By smooth dependence on the initial
data in \eqref{nc:ode}, for all large $j$,
\[
 \|\zeta-\log(B/t)\|_{C^m([-1,L])}\le C_{m,L}\mathfrak m
 \qquad (m\ge0).
\]

Take a smooth function $\chi_c$ equal to zero near $(-\infty,-1]$
and one near $[0,\infty)$. Replace $\zeta$ on the first half by
\[
 \log(B/t)+\chi_c(v)\big(\zeta-\log(B/t)\big).
\]
We continue to denote this profile by $\zeta$. On the cap
$\tau\le-T$ it is round for $v\le-1$, and on the transition
band $-1\le v\le0$ the error in \eqref{nc:ode} is
$O(\mathfrak m)$ in every fixed $C^m$ norm. In particular
$q$ stays positive there. We call $-T\le\tau\le0$ the half-neck.
Reflect by the antipodal map $(\tau,\theta)\mapsto(-\tau,-\theta)$.
The profile is smooth across $\tau=0$ by evenness at $\zeta_+$.

\smallskip
\noindent\textit{Estimates on the half-neck.}
Unless indicated otherwise, bounds on $t$ refer to $r\le1$.
For the linearization in \eqref{nc:L}, we will use $a_*$ to put
the radial part in divergence form. The functions $\sigma$ and
$1-\sigma$ are the relative sizes of the two terms in
$q^k=e^{-2k\zeta}+{\mathfrak m}e^{s\zeta}$. Set
\begin{align}
 \sigma&:=e^{-2k\zeta}q^{-k}=(1+{\mathfrak m} e^{n\zeta})^{-1},&
 a_*&:=e^{-s\zeta}q^{k-1},&
 U&:={\mathfrak m}/a_*=q(1-\sigma),\label{nc:coeffs}\\
 A_0&:=\eta+(k-1)(2+\eta)\sigma,&
 B_0&:=(1+A_0)/(n-1),&
 Z&:=\ell e^\zeta .\label{nc:neck-coeffs}
\end{align}
Equations \eqref{nc:ode}--\eqref{nc:mass} give
\begin{align}
 \zeta''&=((2+\eta)\sigma-\eta)q,\label{nc:vprime}\\
 \sigma'&=-n\zeta'\sigma(1-\sigma),\label{nc:sigmaprime}\\
 a_*'/a_*&=-A_0 \zeta' .\label{nc:deriv}
\end{align}
For \eqref{nc:deriv} use \eqref{nc:vprime}, $q'=-\zeta'\zeta''$ and
$a_*'/a_*=-s\zeta'+(k-1)q'/q$. By \eqref{nc:neck-coeffs},
$B_0=\sigma+(1+\eta)(1-\sigma)/(n-1)$, so $B_0\ge\sigma$
and $B_0\ge(1+\eta)/(n-1)$.
The following estimates are uniform on $-T\le\tau\le0$.
\begin{align}
 e^\zeta&\asymp t,\qquad Z\asymp r,\qquad q\asymp t^{-2}+r^\eta,\label{nc:comp}\\
 G&:=Z+q+\sigma(1-\sigma),\qquad
 \int_{-T}^0 G\,d\tau\le C. \label{nc:G-integral}
\end{align}
Indeed, $0\le\zeta'\le1$. For $-T\le u\le\tau\le0$,
the proof of \eqref{nc:period} gives
\[
 0\le(\tau-u)-(\zeta(\tau)-\zeta(u))
 =\int_u^\tau(1-\zeta'(v))\,dv
 \le T-(\zeta_+-\zeta_-)\le C.
\]
Taking $u=-T$ and using $\log t=\tau+T+\log\sqrt2$ gives
$e^\zeta\asymp t$, whence $Z\asymp\ell t=r$.
Since $\mathfrak m\asymp\ell^s$ by \eqref{nc:period},
\[
 q^k=e^{-2k\zeta}+\mathfrak m e^{s\zeta}
 \asymp t^{-2k}+\ell^s t^s=t^{-2k}+r^s.
\]
This proves \eqref{nc:comp}. Integrating $r+t^{-2}+r^\eta$
against $d\tau=dr/r=dt/t$ gives a uniform bound.
Since $0\le \zeta'\le1$, we have $1-\zeta'\le2q$. Thus \eqref{nc:sigmaprime} gives
\[
 \sigma(1-\sigma)=-\frac{\sigma'}{n}+(1-\zeta')\sigma(1-\sigma)
 \le -\frac{\sigma'}{n}+\frac q2 .
\]
Integration proves \eqref{nc:G-integral}.

On the cap use $q=(1-(\zeta')^2)/2$ for the interpolated profile
and $\sigma=e^{-2k\zeta}q^{-k}$ to define $A_0,B_0$.
Keep $a_*=e^{-s\zeta}q^{k-1}$. The identities involving
$\mathfrak m$ in \eqref{nc:coeffs} apply only on the exact half-neck.

\smallskip
\noindent\textit{Dilation and translation.}
On the exact half-neck these transformations give two solutions
of the linearized equation, as in Han, Li and Teixeira~\cite{lit34-hlt}.
In Euclidean coordinates the radial metric is
$e^{-2(\zeta+\log r)}I$. Pulling it back by $x\mapsto e^\xi x$
replaces $\zeta(\tau)$ by $\zeta(\tau+\xi)$, whose derivative
at $\xi=0$ is $\zeta'(\tau)$.
For the translation $x\mapsto x+\xi e_n$, differentiating
$\zeta+\log r$ gives
\[
 \left.\partial_\xi\big(\zeta(\log|x+\xi e_n|)
          +\log|x+\xi e_n|\big)\right|_{\xi=0}
   = e^{-\tau}(1+\zeta')\theta_n .
\]
This explains the two functions used in
\eqref{nc:radial-jacobi} and \eqref{nc:axial-jacobi}.
We verify their equations directly in Section~\ref{nc:lin}.

\subsection{The rescaled perturbation}

The translation projection detects the odd part of the perturbation
under reflection in $y_n$. In the transverse case this part is
smaller than the even part, so we need its precise order.
For $z$ as in \eqref{nc:variables}, set
\begin{align}
 H&:=A(y')\left(P(\alpha z)+\frac{p_1}{2}b_1^2\right),
 &Y&:=y_n A(y'),\label{nc:profiles}\\
 \rho_j&:=-\frac{p_1\ell}{2d_j}>0,
 &\rho&:=\lim_{j\to\infty}\rho_j
 =\begin{cases}
 0 & \text{in the transverse case},\\
 -p_1\sqrt\alpha/2 & \text{in the full radial case}.
 \end{cases}\label{nc:odd-size}
\end{align}
Here we used $p_1<0$, \eqref{nc:spacing} and \eqref{nc:period}.
Superscripts $+$ and $-$ denote the even and odd parts under
this reflection, acting by pullback on tensors. The limits below hold in
$C^m$ on fixed $y$-balls for every $m$, uniformly in the parameters.

For $x=\ell y$ we have $|S-s_j|\le d_j/2+O(\ell)$ by
\eqref{nc:center} and \eqref{nc:axischart}. Since
$\ell=o(s_j)$ and $d_j\le s_j/32$ for large $j$, we have
$|S-s_j|\le3s_j/128$ and $|X|\le R/2$. Thus both cutoffs
in \eqref{nc:ax-data} and \eqref{nc:critH} are one.
Put $\alpha_j(y):=(\ell\Omega_j(\ell y)/\lambda)^2$.
Then
\begin{align*}
 X'&=\lambda\sqrt{\alpha_j}\,y',\qquad
 A(X')=\lambda^2\alpha_j A(y'),\\
 \frac{S-s_j}{d_j}
 &=-b_1+\frac{\ell}{d_j}\Omega_j(\ell y)(y_n-a_j\ell |y|^2).
\end{align*}
Since $F=F_j$ and $\varepsilon=\Lambda\lambda^\nu$, the
expression for $\mathcal H$ in the derivation of \eqref{nc:tt}
and the definition \eqref{nc:axisdata} give
\begin{equation}\label{nc:Hcrit-local}
 \frac{\mathcal H(\ell y)}{\varepsilon}
 =\alpha_j A(y')\left[
 P(\alpha_j z_\perp)+\frac{p_1}{2}
 \left(\frac{S-s_j}{d_j}\right)^2\right].
\end{equation}

By \eqref{nc:axischart} and \eqref{nc:period},
$\Omega_j(\ell y)\to1$ and $\alpha_j\to\alpha$. The odd part of $1/\Omega_j(\ell y)$ is
$-2a_j\ell y_n/(1+a_j^2)$. Hence
\[
 \alpha_j^-=O(a_j\ell)=o(\rho_j),\qquad
 \frac{S-s_j}{d_j}=-b_1+\frac{\ell}{d_j}y_n+o(\rho_j).
\]
Here $a_j\ell/\rho_j=-2a_jd_j/p_1\to0$. The error in
$\alpha_j^+$ need not be $o(\rho_j)$,
so we take the odd part before passing to the limit.
Since $z_\perp$ is even, each odd term of
$\alpha_j P(\alpha_j z_\perp)$ contains a factor $\alpha_j^-$.
Thus $(\alpha_j P(\alpha_j z_\perp))^-=o(\rho_j)$. For the other
term write $D_j:=(S-s_j)/d_j$. Since $\ell/d_j$ is bounded,
\[
 D_j^+=-b_1+o(\rho_j),\qquad
 D_j^-=(\ell/d_j)y_n+o(\rho_j).
\]
Using $(D_j^2)^-=2D_j^+D_j^-$ and $\alpha_j^+=\alpha+o(1)$
we obtain
\[
 \frac{p_1}{2}(\alpha_jD_j^2)^-
 =-p_1\alpha b_1(\ell/d_j)y_n+o(\rho_j)
 =2b_1\rho_j\alpha y_n+o(\rho_j).
\]
For the even part we have
\[
 (D_j^2)^+=(D_j^+)^2+(D_j^-)^2
 =b_1^2+(\ell/d_j)^2 y_n^2+o(1).
\]
In the transverse case $\ell/d_j\to0$. In the full radial case
$(\ell/d_j)^2\to\alpha$ and $P$ is linear, so
$P(\alpha z_\perp)+p_1\alpha y_n^2/2=P(\alpha z)$.
We conclude that
\begin{align}
 \varepsilon^{-1}\mathcal H^+(\ell y)&\longrightarrow\alpha H,\label{nc:Hcrit-limits}\\
 (\varepsilon\rho_j)^{-1}\mathcal H^-(\ell y)&\longrightarrow 2b_1\alpha Y .\label{nc:Hcrit-odd}
\end{align}

\section{The projected equation}\label{nc:weights}
We first solve \eqref{nc:target} up to two terms corresponding
to dilation and translation along the last axis. We will choose
the scale and center in Section~\ref{nc:projection} to make both
coefficients vanish. Throughout this section the unknown and the
data are invariant under the antipodal map and the reflections
of the first $n-1$ coordinates.

In the moving chart let $\beta:=\exp\mathcal H$ and
$g_{\mathrm{cyl}}:=r^{-2}\beta$. When $\mathcal H=0$ this is
the product metric $g_c$. We add a correction $w$ to the radial
profile $\zeta$ of Section~\ref{nc:radial}. Since
$h=4(1+r^2)^{-2}\beta$, we have
\begin{equation}\label{nc:metric}
 g=e^{2u}h=e^{-2(\zeta+w)}g_{\mathrm{cyl}},\qquad
 u=\log\frac{1+r^2}{2r}-\zeta-w .
\end{equation}
Near $x=0$ we have $\zeta=\log(B/t)$ and $r=\ell t$, so
$u+w=\log((1+r^2)/(2\ell B))$ extends smoothly across the pole.
The same holds at the opposite pole by symmetry.

Set $W:=W_{g_{\mathrm{cyl}}}[-\zeta-w]$ as in \eqref{inner:conformal}.
By \eqref{nc:tt}, $\partial_\tau$ is the unit normal to the spheres
in $g_{\mathrm{cyl}}$. Write $W_T$ for the tangential block of $W$
in a $g_{\mathrm{cyl}}$-orthonormal frame. Since
$g^{-1}A_g=e^{2(\zeta+w)}W$ by \eqref{inner:raise},
\eqref{nc:target} requires $\sigma_k(W)=\binom nk e^{-2k(\zeta+w)}$.

We normalize this equation so that the coefficient of $w''$
is one on the half-neck for $t\ge3$, while the equation extends smoothly
to the poles after division by $q$. On $r\le1$ choose a smooth
cutoff $0\le\chi_1(t)\le1$ equal to zero for $t\le2$ and one
for $t\ge3$. Extend it by antipodal symmetry and set
\begin{equation}\label{nc:G}
 \mathcal G(\mathcal H,w):=\frac{\sigma_k(W)-\binom nk e^{-2k(\zeta+w)}}
 {(1-\chi_1)\binom{n-1}{k-1}q^{k-1}+\chi_1\sigma_{k-1}(W_T)}.
\end{equation}
Diagonalize $W_T$ with eigenvalues $\mu_1,\ldots,\mu_{n-1}$
and write $v_i:=W_{\tau i}$. In a principal minor containing the
radial index, each nonzero product is either the diagonal product
or one with a transposition of the radial index and $i$. Thus
\begin{equation}\label{nc:minor-expansion}
 \sigma_k(W)=W_{\tau\tau}\sigma_{k-1}(W_T)+\sigma_k(W_T)
       -\sum_{i=1}^{n-1}v_i^2\,\sigma_{k-2}(\mu|i),
\end{equation}
where $\mu|i$ omits $\mu_i$ and $\sigma_0=1$.
Only $W_{\tau\tau}$ contains $w''$. For $t\ge3$ its coefficient
in \eqref{nc:G} is therefore one. At $\mathcal H=w=0$, $W_T=qI$
and the denominator is $\binom{n-1}{k-1}q^{k-1}$ for every $\chi_1$.

On the round part of the profile, $e^{-2\zeta}=q=t^2/B^2$ and
$\chi_1=0$. In the coordinates $y=x/\ell$ we obtain
\begin{align}
 g&=e^{-2w}B^{-2}\exp(\mathcal H(\ell y)),\label{nc:cap-metric}\\
 \frac{\mathcal G(\mathcal H,w)}q&=e^{-2kw}\frac{\sigma_k(g^{-1}A_g)-\binom nk}
                                  {\binom{n-1}{k-1}}. \label{nc:pole}
\end{align}
Indeed, the factor $\ell^2$ from the pullback of $\beta$ cancels
$\ell^{-2}$ in $r^{-2}$, giving \eqref{nc:cap-metric}. Since
$\sigma_k(W)=q^k e^{-2kw}\sigma_k(g^{-1}A_g)$, \eqref{nc:G}
gives \eqref{nc:pole}. We use this smooth expression for
$\mathcal G/q$ at the poles.

\subsection{Linearization and cancellation}
We first vary $w$ with $\mathcal H=0$. For a radial function
$w$ with $|\zeta'+w'|<1$, put
\[
 q_w:=\tfrac12\big(1-(\zeta'+w')^2\big)>0,\qquad
 \sigma_w:=e^{-2k(\zeta+w)}q_w^{-k}.
\]
By \eqref{inner:conformal}, $W$ is block diagonal, with
$W_{\tau\tau}=(\zeta+w)''-q_w$ and $W_T=q_w I$. For $t\ge3$,
\eqref{nc:minor-expansion} and $\binom nk/\binom{n-1}{k-1}=2+\eta$
give
\begin{equation}\label{nc:exactG}
 \mathcal G(0,w)=(\zeta+w)''+\eta q_w-(2+\eta)e^{-2k(\zeta+w)}q_w^{1-k}.
\end{equation}
For an arbitrary variation $\phi$ of $w$, let $\dot W$ denote
the corresponding variation of $W$. By \eqref{inner:conformal},
\[
 \dot W_{\tau\tau}=\phi''+(\zeta'+w')\phi',\qquad
 \tr\dot W_T=\Delta_\theta\phi-(n-1)(\zeta'+w')\phi'.
\]
The mixed entries in \eqref{nc:minor-expansion} contribute
nothing to first order. To differentiate the tangential terms,
we use the identity
\[
 \frac{D\sigma_m(q_w I)[\dot W_T]}{\sigma_m(q_w I)}
 =\frac{\binom{n-2}{m-1}q_w^{m-1}\tr\dot W_T}
        {\binom{n-1}{m}q_w^m}
 =\frac{m}{(n-1)q_w}\tr\dot W_T .
\]
In fact, each diagonal entry occurs in $\binom{n-2}{m-1}$
principal minors. Applying this identity for $m=k,k-1$ gives
\begin{align*}
 D_w\mathcal G(0,w)[\phi]
 &=\dot W_{\tau\tau}
   +\frac{1+\eta+(k-1)(2+\eta)\sigma_w}{n-1}\tr\dot W_T
   +2n\sigma_w q_w\phi .
\end{align*}
Write $A_w,B_w$ for the expressions in \eqref{nc:neck-coeffs}
with $\sigma$ replaced by $\sigma_w$. Since
$(n-1)B_w=1+A_w$, we get
\begin{equation}\label{nc:linu}
 D_w\mathcal G(0,w)[\phi]
 =\phi''-A_w(\zeta'+w')\phi'+B_w\Delta_\theta\phi+2n\sigma_w q_w\phi .
\end{equation}
In particular, none of these coefficients involves $w''$.
This will be used in \eqref{nc:radialdiff} for the nonlinear error.

On the whole cylinder we use the linear operator
\begin{equation}\label{nc:L}
 Lw:=a_*^{-1}(a_* w')'+B_0\Delta_\theta w+2n\sigma q\,w .
\end{equation}
On the half-neck, \eqref{nc:deriv} and \eqref{nc:linu} give
$L=D_w\mathcal G(0,0)$ for $t\ge3$. This also holds for $t<3$ on
the half-neck. Indeed, the numerator of \eqref{nc:G} vanishes
at $(0,0)$ by \eqref{nc:ode}, so only the value of the denominator
enters the derivative, and this value is independent of $\chi_1$.

For $\tau\le-T-1$ we have $\sigma=B_0=1$, $q=(t/B)^2$ and
$a_*=(t/B)^{n-2}$. Since $g_*=(t/B)^2g_c$ in these coordinates,
\[
 \Delta_*=(B/t)^2\big(\partial_\tau^2+
 (n-2)\partial_\tau\log(t/B)\,\partial_\tau+\Delta_\theta\big).
\]
Thus $L/q=\Delta_*+2n$ there and again $L=D_w\mathcal G(0,0)$.
On $-T-1\le\tau\le-T$ the profile differs from $\log(B/t)$ by
$O(\mathfrak m)$ in every fixed $C^m$ norm, and $q$ is bounded
below. It follows that $\mathcal G(0,0)$ and the coefficients of
$D_w\mathcal G(0,0)-L$ are $O(\mathfrak m)$ in these norms on
this band and vanish elsewhere on $r\le1$.

We next vary the metric. In the nonlinear equation we will
apply the following cancellation with $w$ equal to the spherical
mean of the correction.

\begin{lemma}\label{nc:cancellation}
For every radial $w$ for which the quotient is defined and for every
perturbation satisfying \eqref{nc:tt},
$D_{\mathcal H}\mathcal G(0,w)[\mathcal H]=0$ pointwise.
\end{lemma}
\begin{proof}
Put $\beta_\xi:=\exp(\xi\mathcal H)$ and $f:=\zeta+w+\log r$, so
$g=e^{-2f}\beta_\xi$. Since $\beta_\xi x=x$ and $\det\beta_\xi=1$,
the radial lines are unit speed geodesics and the volume density
is Euclidean. Thus
\[
 (\nabla_{\beta_\xi}^2 f)_{rr}=f_{rr},\quad
 |df|_{\beta_\xi}^2=f_r^2,\quad
 \Delta_{\beta_\xi}f=r^{1-n}\partial_r(r^{n-1} f_r).
\]
In particular, the tangential trace of the Hessian in $\beta_\xi$
is $\Delta_{\beta_\xi}f-f_{rr}=(n-1)f_r/r$.
Using \eqref{inner:conformal} with $u=-f$ and raising one index
with $g_{\mathrm{cyl}}^{-1}=r^2\beta_\xi^{-1}$, we see that the
radial entry and tangential trace of $W-r^2\beta_\xi^{-1}A_{\beta_\xi}$
are
\[
 r^2\left(f_{rr}+\tfrac12 f_r^2\right),\qquad
 (n-1)r^2\left(\frac{f_r}{r}-\tfrac12 f_r^2\right),
\]
respectively. Both are independent of $\xi$.

It remains to vary $r^2\beta_\xi^{-1}A_{\beta_\xi}$ at $\xi=0$.
Since $A_I=0$, the derivative of $\beta_\xi^{-1}$ contributes
nothing. By \eqref{nc:ricci-var}, \eqref{nc:tt} and
\eqref{intro:schouten},
\[
 \Ric'_I[\mathcal H]=-\tfrac12\Delta_I\mathcal H,\qquad
 R'_I[\mathcal H]=0,\qquad
 A'_I[\mathcal H]=-\frac{\Delta_I\mathcal H}{2(n-2)}.
\]
Applying $\Delta_I$ to $\mathcal H x=0$ gives
$(\Delta_I\mathcal H)x=-2\operatorname{div}_I\mathcal H=0$.
Thus $A'_I[\mathcal H]$ has zero radial entry and, being trace
free, zero tangential trace as well.
At $\xi=0$ the tangential block of $W$ is scalar and the mixed
entries vanish. As in the proof of \eqref{nc:linu}, only the radial
entry and tangential trace enter the first variations of
$\sigma_k(W)$ and $\sigma_{k-1}(W_T)$. Hence the numerator and
denominator in \eqref{nc:G} both have zero first variation.
\end{proof}

\subsection{Bounds for the perturbation}
We first bound $\mathcal H$ and its odd part under reflection in
$x_n$. We then use Lemma~\ref{nc:cancellation} to choose a weight
for the resulting quadratic error in \eqref{nc:G}.

Fix $0<\gamma<1$. On the half-neck let $\|\cdot\|_{m,\gamma;\tau}$
denote the $C^{m,\gamma}$ norm for the product metric $g_c$ on
a band of fixed small width centered at $\tau$, truncated at the
ends of $[-T,0]$. We evaluate radial weights at the center.
For $\mathcal H$ we use its Cartesian matrix entries as functions
of $(\tau,\theta)$. Passing to product frames on a band gives
equivalent norms, since the change of orthonormal frame depends
only on $\theta$. On the cap we use $C^{m,\gamma}$ in $|y|\le\sqrt2$.

\smallskip\noindent
\textit{The perturbation on each band.}
By \eqref{nc:axischart}, on $r\le1$ we have
\[
 |X-a_j e_n|=r\sqrt{(1+a_j^2)\Omega_j(x)}\asymp r.
\]
Thus the opposite ball does not meet this half for $R$ small
and $|a_j|<R/4$. Bands meeting the support of $\mathcal H$
satisfy $r\le CR$. Denote by $E$ an upper bound for
$\|\mathcal H\|_{2,\gamma;\tau}$ and the corresponding norm of
its reflection, with $E=0$ on bands disjoint from the support.
We can choose $E$ so that
\begin{equation}\label{nc:Ecrit}
 \|\mathcal H^-\|_{2,\gamma;\tau}\le C E\min(1,\rho_j Z/\ell).
\end{equation}
For some fixed small $\delta_*>0$ we have
\begin{align}
 E&\le C\Lambda\lambda^{\nu-d}r^d
       &&(r\le\delta_*s_j),\label{nc:ax-near}\\
 E&\le C\Lambda
 \begin{cases}
  r^\nu&\nu=d,\\
  r^{\nu+2}&\nu>d
 \end{cases}
       &&(r\ge\delta_*s_j).\label{nc:far-bound}
\end{align}

Suppose first that $r\le\delta_*s_j$. By \eqref{nc:center}
and \eqref{nc:axischart}, on the entire band we have
\[
 |S-s_j|\le d_j/2+Cr\le 3s_j/128
\]
if $\delta_*$ is small. Hence $F=F_j$ by \eqref{nc:ax-data}
and $\chi=1$. The following bounds include three derivatives
in $(\tau,\theta)$, which suffice for $C^{2,\gamma}$. By
\eqref{nc:axischart}, $X'$ and $S-a_j$ are $O(r)$ with these
derivatives. Since $d_j\ge\lambda$ and $r\gtrsim\lambda$, we get
\[
 \frac{z_\perp(X)}{\lambda^2}\le C(r/\lambda)^2,\qquad
 \left|\frac{S-s_j}{d_j}\right|\le C(1+r/d_j)\le Cr/\lambda .
\]
Thus the bracket in \eqref{nc:axisdata} is $O((r/\lambda)^{2J})$
since $J\ge1$. Using $|A(X')|\le Cr^2$ in \eqref{nc:critH} yields
\[
 E\le C\Lambda r^2\lambda^{\nu-2}(r/\lambda)^{2J}
   =C\Lambda\lambda^{\nu-d}r^d.
\]
For $r\le d_j$ we also have
\[
 \Omega_j(x)=\Omega_j(0)+O(|a_j|r),\qquad
 \frac{S-s_j}{d_j}=-b_1+O(r/d_j).
\]
Replacing these two factors by their values at zero makes
$\mathcal H$ even in $x_n$, since $X'=\Omega_j(x)x'$.
The change is bounded by $CEr/d_j$, including the derivatives
above. For $r>d_j$ we use the bound $CE$ for the odd part.
This proves \eqref{nc:Ecrit} in the inner region because
$\rho_j Z/\ell\asymp r/d_j$ by \eqref{nc:odd-size}
and \eqref{nc:comp}.

Suppose now that $r\ge\delta_*s_j$. For each cutoff in
\eqref{nc:ax-data} met by the band, $|S-s_m|\le s_m/32$ at some
point. At that point
\[
 \frac{31}{32}s_m\le |S|\le |a_j|+Cr\le C r .
\]
By the derivative estimates following \eqref{nc:ax-data}, each
localized term and its first three band derivatives are bounded,
for any $L>0$, by
\[
 C\Lambda\lambda_m^{1/2}(1+r/s_m)^3
 \le C_L\Lambda s_m^L\le C_L\Lambda r^L .
\]
Indeed, each band derivative of a cutoff argument contributes
$O(r/s_m)$, and $\lambda_m^{1/2}=e^{-m^2/2}$ decays faster than
any power of $s_m=2^{-m}$. The outer cutoff has bounded band
derivatives since they occur only at $r\asymp R$. At each point
at most one interval contributes. Taking $L=\nu+2$ proves
\eqref{nc:far-bound}, since the only term independent of the
intervals is $\Lambda p_J A(X')z_\perp(X)^J$ of order $r^d$
when $\nu=d$. Also $r/d_j$ is bounded below here, which gives
\eqref{nc:Ecrit}.

On the cap, \eqref{nc:Hcrit-limits} and \eqref{nc:Hcrit-odd} give
\[
 \|\mathcal H\|_{2,\gamma;{\rm cap}}\le C\varepsilon,\qquad
 \|\mathcal H^-\|_{2,\gamma;{\rm cap}}\le C\varepsilon\rho_j.
\]

\smallskip\noindent
\textit{The weight for the quadratic error.}
At $(\mathcal H,w)=(0,0)$, \eqref{nc:vprime} bounds $W/q$
uniformly on the half-neck. At $w=0$ the perturbation changes
$W/q$ by $O(E/q)$. When $E/q$ is small we can divide the numerator
and denominator in \eqref{nc:G} by $q^k$ and $q^{k-1}$, respectively,
to express $\mathcal G/q$ as a smooth function of $W/q$ with
denominator bounded away from zero. Lemma~\ref{nc:cancellation}
then gives
\[
 \mathcal G(\mathcal H,0)-\mathcal G(0,0)=O\big(q(E/q)^2\big)=O(E^2/q).
\]
We choose the weight to bound $E^2/q$ and verify the smallness
of $E/q$ below.

Where $\sigma\ge1/2$,
$q=e^{-2\zeta}\sigma^{-1/k}\asymp t^{-2}$ by \eqref{nc:comp}.
For large $j$ this region lies in $r<\delta_*s_j$.
Indeed, for $r\ge \delta_*s_j$, \eqref{nc:period}, \eqref{nc:coeffs}
and \eqref{nc:comp} give
\begin{equation}\label{nc:ax-far}
 \mathfrak m e^{n\zeta}\gtrsim\ell^s(s_j/\ell)^n
 =\ell^{-2k}s_j^n\longrightarrow\infty ,
\end{equation}
since $\ell\asymp e^{-j^2}$ and $s_j=2^{-j}$. Thus
$\sigma=(1+\mathfrak m e^{n\zeta})^{-1}<1/2$ there.
On $\sigma\ge1/2$, \eqref{nc:ax-near}, \eqref{nc:coeffs} and
$\ell\asymp\lambda$ now give
\[
 E\le C\Lambda\lambda^{\nu-d}(\ell t)^d\le C\varepsilon t^d,
 \qquad a_*=e^{-s\zeta}q^{k-1}\asymp t^{-s-2(k-1)}=t^{2-n}.
\]
Thus $E^2/q\le C\varepsilon^2 t^{2d+2}$ here. We express this
power of $t$ in terms of $a_*$ and use the resulting weight
throughout the half-neck. Set
\begin{equation}\label{nc:Q}
 \vartheta:=\frac{2d+2}{n-2},\qquad Q:=\varepsilon^2 a_*^{-\vartheta}.
\end{equation}
By \eqref{nc:inequalities}, $\vartheta<1$. This makes $a_* Q$
integrable in $\tau$ uniformly in the length of the half-neck.
Indeed, integrating $a_*'/a_*=-A_0\zeta'\le-\eta\zeta'$ from
\eqref{nc:deriv} and using \eqref{nc:comp} gives, for
$-T\le u\le\tau\le0$,
\begin{equation}\label{nc:power-growth}
 \frac{a_*(\tau)}{a_*(u)}\le
 e^{-\eta(\zeta(\tau)-\zeta(u))}\le C e^{-\eta(\tau-u)}.
\end{equation}
Taking $u=-T$ and using $a_*(-T)\asymp1$ and
$t=\sqrt2 e^{\tau+T}$, we obtain, with $\omega_*:=(1-\vartheta)\eta>0$,
\begin{equation}\label{nc:power-tail}
 a_* Q=\varepsilon^2 a_*^{1-\vartheta}
 \le C\varepsilon^2 t^{-\omega_*}.
\end{equation}

\smallskip\noindent
\textit{Comparison with $q$.}
Fix $\Lambda\ge1$. We claim that by taking $R$ small, then $j_0$
large and finally $j$ sufficiently large, we have on the half-neck,
with $C$ independent of $\Lambda$, $j$ and $(\alpha,b_1)$,
\begin{align}
 Q/q&\le \Lambda^{-3}Z^2,\label{nc:Qsmall}\\
 E/q&\le C\Lambda^{-1}Z,\label{nc:Efirst}\\
 E^2/q&\le C Q+C\Lambda^{-2}UZ^2 .\label{nc:Esmall}
\end{align}
We first prove \eqref{nc:Qsmall}. Since $q=e^{-2\zeta}\sigma^{-1/k}$
and $a_*^{-1}=e^{(n-2)\zeta}\sigma^{1-1/k}$,
\[
 \frac{Q}{qZ^2}
 =\frac{\varepsilon^2}{\ell^2} e^{(2d+2)\zeta}
      \sigma^{\vartheta+(1-\vartheta)/k}.
\]
Now $\vartheta>(2d+2)/n$, $0<\sigma\le1$ and
$\sigma e^{n\zeta}\le1/\mathfrak m$ by \eqref{nc:coeffs}.
Using $\mathfrak m\asymp\ell^s$ and
$\varepsilon^2\asymp\Lambda^2\ell^s$ gives
\[
 \frac{Q}{qZ^2}
 \le \frac{\varepsilon^2}{\ell^2}
     (\sigma e^{n\zeta})^{(2d+2)/n}
 \le C\Lambda^2\ell^{s-2-(2d+2)s/n}.
\]
The exponent is positive. Indeed $s\ge2d$, $4\le d\le10$ and
$n\ge27\ge2d+7$ give
\[
 n\left(1-\frac2s\right)
 \ge (2d+7)\left(1-\frac1d\right)
 =2d+5-\frac7d>2d+2 .
\]
This proves \eqref{nc:Qsmall} for fixed $\Lambda$ and large $j$.

To prove \eqref{nc:Efirst}, it suffices to show that wherever $E>0$,
\begin{equation}\label{nc:near-ratio}
 \frac{E}{qZ}\le C\Lambda r^{1/3}.
\end{equation}
By \eqref{nc:ax-near}, $r=\ell t$ and $\ell\asymp\lambda$,
\[
 E\le C\Lambda r^\nu t^{d-\nu}\qquad (r\le\delta_*s_j).
\]
If $k\ge3$, then $t\ge\sqrt2$ and $\nu\ge d$, so this and
\eqref{nc:far-bound} give $E\le C\Lambda r^\nu$ on the whole
half-neck. Since $q\gtrsim r^\eta$ and $Z\asymp r$ by \eqref{nc:comp},
\[
 \frac{E}{q Z}\le C\Lambda r^{\nu-1-\eta},\qquad
 \nu-1-\eta=\frac{s(k-2)}{2k}-1\ge\frac13
\]
by $s\ge 2d\ge8$.

For $k=2$ we have $\eta=\nu$ and $\nu-d\ge3/2$ by \eqref{nc:gain}.
The bound $q\gtrsim r^\nu$ alone would give only
$E/(qZ)\le C\Lambda/r$ if we discarded $t^{d-\nu}$.
In the inner region $t^{d-\nu}\le t^{-1}$. To cancel this factor
we use the geometric mean of the two terms in \eqref{nc:comp},
\[
 q\gtrsim t^{-2}+r^\nu\ge2t^{-1}r^{\nu/2},\qquad
 \frac{E}{qZ}\le C\Lambda\frac{r^\nu t^{-1}}{r^{1+\nu/2}t^{-1}}
 =C\Lambda r^{\nu/2-1}.
\]
In the outer region \eqref{nc:far-bound} gives
$E/(qZ)\le C\Lambda r^{\nu+2}/r^{\nu+1}=C\Lambda r$.
Since $\nu/2-1\ge19/4$, this proves \eqref{nc:near-ratio}
also for $k=2$. In particular, for $(k,n)=(2,27)$ we have
$d=10$, $s=23$ and $\nu=23/2$. The bounds in the inner region read
\[
 \frac{Q}{qZ^2}\le C\Lambda^2\ell^{61/27},\qquad
 \frac{E}{qZ}\le C\Lambda r^{19/4}.
\]
For all $k\ge2$ we have $r\le CR$ wherever $E>0$.
Taking $R^{1/3}\le\Lambda^{-2}$ in \eqref{nc:near-ratio}
gives \eqref{nc:Efirst}.

Finally, for $\sigma\ge1/2$ we have
$E^2/q\le C\varepsilon^2 t^{2d+2}\le C Q$. For $\sigma<1/2$
we have $q\le2U$ by \eqref{nc:coeffs}, and hence
\[
 E^2/q=q(E/q)^2\le 2U(E/q)^2\le C\Lambda^{-2}UZ^2
\]
by \eqref{nc:Efirst}. This proves \eqref{nc:Esmall}.

\subsection{A uniform linear estimate}\label{nc:lin}

We seek an estimate independent of the length $T$ of the
half-neck. Since $L$ has radial coefficients, we can treat the
spherical mean and the first harmonics by ordinary differential
equations. The eigenvalues of $-\Delta_\theta$ on all higher
harmonics are at least $2n$, so we can estimate them together.

At each radius write
\begin{equation}\label{12132011}
 \langle w\rangle:=\frac1{|\mathbb S^{n-1}|}
       \int_{\mathbb S^{n-1}}w\,d\theta,\qquad
 \|w\|_2:=\langle |w|^2\rangle^{1/2},
\end{equation}
where $d\theta$ is the round area measure. By the reflections in
Section~\ref{nc:background}, the only first harmonic left is
$\theta_n$. Since $\langle\theta_n^2\rangle=1/n$, we have
\[
 w_\perp:=w-\langle w\rangle=w^{(1)}\theta_n+\Pi_{\ge2}w ,
 \qquad w^{(1)}:=n\langle w\theta_n\rangle .
\]
Here $\Pi_{\ge2}$ projects onto spherical harmonics of degree
at least two. We use the same notation for $f$.

On the half-neck we use $W_i$ for the solution and $S_i$ for the
source, with $i=0$ for the mean and $i=1$ for the part of mean
zero. With $Q$ from \eqref{nc:Q} and $G$ from \eqref{nc:G-integral}, put
\begin{align}
 W_i&:=\Lambda Q+\Lambda^{-1} U Z^i,\quad i=0,1,\label{nc:WS}\\
 S_i&:=\Lambda Q+\Lambda^{-1} U Z^i G,\quad i=0,1.\label{nc:source-weight}
\end{align}
The $Q$ term accounts for the quadratic error near the cap
by \eqref{nc:Esmall}. The radial correction may also have size
comparable to $U$. For the part of mean zero the extra factor
$Z\asymp r$ compensates for $\ell/r$ in the translation projection.
In the source term we need the further factor $G$ to control
integration over the neck. Indeed, by \eqref{nc:coeffs} and
\eqref{nc:G-integral},
\[
 \int_{-T}^0 a_* U\,d\tau=\mathfrak m T,\qquad
 \int_{-T}^0 a_* UG\,d\tau
 =\mathfrak m\int_{-T}^0 G\,d\tau\le C\mathfrak m .
\]
Extend $W_i,S_i$ to the cap by their values at $-T$, keeping
the coefficients of $L$ given by the radial profile.

We require $w\in C^{2,\gamma}(\mathbb S^n)$ and $f=q\widetilde f$
with $\widetilde f\in C^{0,\gamma}(\mathbb S^n)$. Both $w$ and
$\widetilde f$ have the symmetries fixed at the beginning of this
section. At the poles we use the continuous extension of the
equation divided by $q$.
Define $\|w\|_{\mathcal B_2}$ as the least $K$ such that for
$(\phi,i)=(\langle w\rangle,0),(w_\perp,1)$,
\[
 \|\phi\|_{2,\gamma;{\rm cap}}\le K W_i(-T),\qquad
 \|\phi\|_{2,\gamma;\tau}\le K W_i(\tau)\quad(-T\le\tau\le0).
\]
Similarly $\|f\|_{\mathcal B_0}$ is the least $K$ such that for
$(\phi,i)=(\langle f\rangle,0),(f_\perp,1)$,
\[
 \|\phi/q\|_{0,\gamma;{\rm cap}}\le K W_i(-T),\qquad
 \|\phi\|_{0,\gamma;\tau}\le K S_i(\tau)\quad(-T\le\tau\le0).
\]
We denote these spaces by $\mathcal B_2$ and $\mathcal B_0$.
For fixed $j$ they are Banach spaces with norms equivalent to the
usual H\"older norms of $w$ and $\widetilde f$, respectively.
Indeed, $q>0$ away from the poles and all weights are positive
on $[-T,0]$. At the common boundary of the two regions,
$y=\sqrt2 e^{\tau+T}\theta$, so both coordinate systems are regular
there. H\"older quotients across the boundary are controlled by
splitting at a point on it. Spherical averaging is bounded in the
cap norms, since $\langle w\rangle(y)=\int_{O(n)}w(Oy)\,dO$
for normalized Haar measure $dO$.

We will use that $W_i,S_i$ are uniformly comparable to their
values at the center of each band, independently of $T$. Indeed,
\eqref{nc:vprime}--\eqref{nc:deriv} give bounded logarithmic
derivatives of $q,\sigma,1-\sigma,a_*,Z$ on the half-neck.
Products, powers and positive sums preserve this bound up to a
fixed factor, which gives the claim.

Choose a smooth, nonnegative, nonzero radial function $\chi_*$
supported in an annulus strictly inside $0<t<\sqrt2/e$.
For $\Phi_i$ in \eqref{dim:tests}, set $F_i:=q\chi_*\Phi_i$
on the first half and extend by antipodal symmetry.
Since $\Phi_0$ is even and $\Phi_1$ is odd in $y_n$, we have
\begin{equation}\label{nc:D}
 \int_{\mathbb R^n}\chi_*\Phi_0\Phi_1\,dv_*=0,\qquad
 \int_{\mathbb R^n}\chi_*\Phi_i^2\,dv_*>0\quad(i=0,1).
\end{equation}
The two conditions at $-T$ below fix the amplitudes of the two
round solutions $\Phi_0,\Phi_1$. Indeed, at $t=\sqrt2$ we have
$\partial_\tau\Phi_0=t\partial_t\Phi_0=1$ and the coefficient of
$\theta_n$ in $\Phi_1$ is $1/\sqrt2$.

\begin{lemma}\label{nc:inverse}
Fix $\Lambda$ sufficiently large and let $j$ be sufficiently large
depending on $\Lambda$. For each $f\in\mathcal B_0$ there is a unique
triple $(w,c_0,c_1)\in\mathcal B_2\times\mathbb R^2$ such that
\begin{equation}\label{nc:proj}
 Lw=f+c_0F_0+c_1F_1,\qquad
 \langle w'\rangle(-T)=w^{(1)}(-T)=0.
\end{equation}
Moreover,
\begin{equation}\label{nc:invbound}
 \|w\|_{\mathcal B_2}+(\Lambda\varepsilon^2)^{-1}(|c_0|+|c_1|)
 \le C\|f\|_{\mathcal B_0},
\end{equation}
where $C$ is independent of $\Lambda$, $j$ and the parameters
$(\alpha,b_1)$.
\end{lemma}

\begin{proof}
\textit{Reduction to an a priori estimate.}
For fixed $j$, $L/q$ is a smooth elliptic operator on $\mathbb S^n$,
since $B_0>0$ and $L/q=\Delta_*+2n$ near either pole.
On the invariant H\"older spaces, consider the map
\[
 (w,c_0,c_1)\longmapsto
 \left(\frac{Lw-c_0F_0-c_1F_1}{q},\,\langle w'\rangle(-T),\,w^{(1)}(-T)\right).
\]
For $M>2n\sup\sigma$, the operator $L/q-M$ is an isomorphism
from $C^{2,\gamma}$ to $C^{0,\gamma}$ on the sphere. Indeed, the
maximum principle and Schauder estimates give an a priori bound
along the segment joining $\Delta_{\mathbb S^n}-M$ to $L/q-M$,
since the leading part is uniformly elliptic and the zeroth
order coefficient is strictly negative. The conclusion follows
by the method of continuity. This bound may depend on $j$.
Uniqueness preserves the symmetries.

The displayed map differs from $\operatorname{diag}(L/q-M,I_2)$
by a compact operator. The inclusion
$C^{2,\gamma}\hookrightarrow C^{0,\gamma}$ is compact, and the
terms involving $F_i$ and the conditions at $-T$ have finite rank.
The Fredholm alternative therefore reduces existence to injectivity.
Thus it remains to prove the uniform estimate \eqref{nc:invbound}.
By linearity we may assume $\|f\|_{\mathcal B_0}\le1$.
When $f=0$ the same bound then holds for every multiple of the
solution, forcing $w=c_0=c_1=0$.

\smallskip\noindent
\textit{Two integral estimates for the weights.}
The equations for the first two modes will require integration
from both ends of the half-neck. For $-T\le u\le\tau\le0$,
\eqref{nc:power-growth}, $U=\mathfrak m/a_*$ and the monotonicity
of $Z$ give
\[
 \frac{Q(u)}{Q(\tau)}
 =\left(\frac{a_*(\tau)}{a_*(u)}\right)^\vartheta
 \le C e^{-\vartheta\eta(\tau-u)},\qquad
 \frac{(U Z^i)(u)}{(U Z^i)(\tau)}
 \le C e^{-\eta(\tau-u)} .
\]
Integrating the two terms in \eqref{nc:WS} separately gives
\begin{equation}\label{nc:tail-left}
 \int_{-T}^\tau W_i(u)\,du\le C W_i(\tau).
\end{equation}
In the other direction, $a_*Q=\varepsilon^2 a_*^{1-\vartheta}$
and $a_*U=\mathfrak m$. By \eqref{nc:power-growth},
\eqref{nc:G-integral} and $Z(\tau)\le Z(u)$ for $u\ge\tau$,
\begin{equation}\label{nc:tails}
 \begin{aligned}
 Z(\tau)^i\int_\tau^0 a_* S_i Z^{-i}\,du
 &\le C\Lambda(a_*Q)(\tau)\int_\tau^0 e^{-\omega_*(u-\tau)}\,du\\
 &\quad+\Lambda^{-1}\mathfrak m Z(\tau)^i\int_\tau^0 G\,du
 \le C(a_*W_i)(\tau).
 \end{aligned}
\end{equation}
We also have $S_i\le C W_i$ since $G$ is bounded, and
\begin{equation}\label{nc:weight-ends}
 W_i(-T)\asymp\Lambda\varepsilon^2,\qquad W_i(0)\le C/\Lambda .
\end{equation}
At $-T$, $a_*\asymp1$ gives $Q\asymp\varepsilon^2$ and
$U\asymp\mathfrak m\le C\Lambda^{-2}\varepsilon^2$
by \eqref{nc:mratio}. At $0$ use \eqref{nc:Qsmall}, $U\le q=1/2$
and $Z\asymp1$.

\smallskip\noindent
\textit{The equations for the mean and the first harmonic.}
For a harmonic of degree $m$ the operator \eqref{nc:L} reduces to
\[
 L_m v:=a_*^{-1}(a_*v')'+\big(2n\sigma q-m(m+n-2)B_0\big)v .
\]
Put
\[
 v_0:=\langle w\rangle,\quad v_1:=w^{(1)},\qquad
 f_0:=\langle f\rangle,\quad f_1:=f^{(1)} .
\]
Antipodal symmetry gives $v_i(-\tau)=(-1)^i v_i(\tau)$ and hence
$v_0'(0)=v_1(0)=0$. Since $F_0=F_1=0$ on $[-T,0]$,
\eqref{nc:proj} and the norm of $f$ give
\[
 L_i v_i=f_i,\qquad |f_i|\le C S_i,\qquad
 v_0'(-T)=v_0'(0)=v_1(-T)=v_1(0)=0 .
\]
For any solution of $L_i\psi=0$, subtracting $v_i L_i\psi$
from $\psi L_i v_i$ cancels the zeroth order terms. The divergence
form of $L_i$ then gives
\begin{equation}\label{nc:wronskian}
 \big(a_*(\psi v_i'-\psi'v_i)\big)'=a_*\psi L_i v_i .
\end{equation}

\smallskip\noindent
\textit{The spherical mean on the half-neck.}
We first estimate the unknown value $v_0(-T)$. The dilation
in Section~\ref{nc:radial} shifts $\tau$ by a constant.
Since \eqref{nc:ode} is autonomous, $\zeta(\tau+\xi)$ solves
the same equation in the interior of the half-neck for small
$\xi$. Differentiating at $\xi=0$ gives $L_0\zeta'=0$ since
$L=D_w\mathcal G(0,0)$ there. Thus, by \eqref{nc:deriv},
\begin{equation}\label{nc:radial-jacobi}
 L_0\zeta'=\zeta'''-A_0\zeta'\zeta''+2n\sigma q \zeta'=0 .
\end{equation}
Since $\zeta'$ vanishes at both ends, \eqref{nc:wronskian}
with $\psi=\zeta'$ yields
\begin{equation}\label{nc:radial-pair}
 a_*(-T)\zeta''(-T)v_0(-T)
 =a_*(0)\zeta''(0)v_0(0)+\int_{-T}^0 a_*\zeta' f_0\,d\tau .
\end{equation}
At the turning points $q=1/2$, while $\sigma(-T)\to1$
and $\sigma(0)\to0$. Thus $\zeta''(-T)\to1$ and
$a_*(0)=\mathfrak m/U(0)\asymp\mathfrak m$ by
\eqref{nc:coeffs} and \eqref{nc:vprime}.
Let $K:=\|v_0/W_0\|_{L^\infty[-T,0]}$. By \eqref{nc:tails}
with $i=0$ and $\tau=-T$,
\[
 \left|\int_{-T}^0 a_*\zeta' f_0\,d\tau\right|
 \le C\int_{-T}^0 a_* S_0\,d\tau\le C W_0(-T).
\]
The boundary term at $0$ is bounded by $C\mathfrak m W_0(0)K$.
By \eqref{nc:weight-ends} and \eqref{nc:mratio},
\[
 \frac{\mathfrak m W_0(0)}{W_0(-T)}
 \le C\frac{\mathfrak m}{\Lambda^2\varepsilon^2}
 \le C\Lambda^{-4}.
\]
Since $a_*(-T)\zeta''(-T)$ is bounded below by a positive
constant, \eqref{nc:radial-pair} gives
\begin{equation}\label{nc:radial-start}
 |v_0(-T)|\le C W_0(-T)+C\mathfrak m W_0(0)K
 \le C(1+\Lambda^{-4}K)W_0(-T).
\end{equation}
Fix $h>0$ and take $T>h$. On $[-T,-T+h]$ the coefficients
of $L_0$ are bounded and $|f_0|\le C_h W_0(-T)$.
By \eqref{nc:radial-start}, $v_0'(-T)=0$ and Gronwall's
inequality,
\[
 |v_0(\tau)|\le C_h(1+\Lambda^{-4}K)W_0(-T).
\]
For the rest of the interval we use the decay of the zeroth
order coefficient. Integrating $L_0 v_0=f_0$ from $\tau$ to
$0$, where $v_0'(0)=0$, gives
\[
 a_*(\tau)v_0'(\tau)
 =\int_\tau^0 a_*(2n\sigma q v_0-f_0)\,du.
\]
The product $a_* W_0=\Lambda\varepsilon^2a_*^{1-\vartheta}
+\Lambda^{-1}\mathfrak m$ is decreasing. By \eqref{nc:comp},
$\sigma q=\sigma^{1-1/k}e^{-2\zeta}\le Ct^{-2}$.
Since $t(u)=t(\tau)e^{u-\tau}$,
\[
 \int_\tau^0 a_*W_0\sigma q\,du
 \le C(a_*W_0)(\tau)t(\tau)^{-2}
           \int_\tau^0 e^{-2(u-\tau)}\,du .
\]
Together with \eqref{nc:tails}, this gives
\begin{equation}\label{nc:radial-derivative}
 \begin{aligned}
 |v_0'(\tau)|
 &\le \frac{C}{a_*(\tau)}\int_\tau^0
       a_*\big(S_0+\sigma q W_0 K\big)\,du\\
 &\le C(1+t(\tau)^{-2}K)W_0(\tau).
 \end{aligned}
\end{equation}
For $\tau\ge -T+h$ we have $t(\tau)^{-2}\le e^{-2h}/2$.
Integrating \eqref{nc:radial-derivative} from $-T+h$, we obtain
\[
 |v_0(\tau)|
 \le C_h(1+\Lambda^{-4}K)W_0(-T)
      +C(1+e^{-2h}K)\int_{-T+h}^\tau W_0(u)\,du.
\]
Dividing by $W_0(\tau)$, using \eqref{nc:tail-left} and
$W_0(-T)\le W_0(\tau)$, and combining both intervals gives
\[
 K\le C_h+(C_h\Lambda^{-4}+Ce^{-2h})K .
\]
Choose $h$ and then $\Lambda$ large enough that the coefficient
of $K$ on the right is at most $1/2$. Taking $j$ sufficiently
large now gives $|v_0|\le CW_0$ on the half-neck.

\smallskip\noindent
\textit{The first harmonic on the half-neck.}
We use the translation in Section~\ref{nc:radial} to obtain a
positive solution of $L_1 u_-=0$. In fact, $(n-1)B_0=1+A_0$
and $(\zeta')^2-1=-2q$ give
\begin{align*}
 e^\tau L_1(e^{-\tau}(1+\zeta'))
 &=L_0\zeta'-2\zeta''+A_0(\zeta'-1)(1+\zeta')+2n\sigma q\\
 &=-2\big(\zeta''+A_0 q-n\sigma q\big)=0
\end{align*}
by \eqref{nc:radial-jacobi} and
$\zeta''=(n\sigma-A_0)q$ from \eqref{nc:vprime}.
Since $0\le\zeta'\le1$ and $e^\tau=r\asymp Z$, this gives
\begin{equation}\label{nc:axial-jacobi}
 u_-:=e^{-\tau}(1+\zeta')\asymp Z^{-1},\qquad L_1u_-=0 .
\end{equation}
With $\varphi:=v_1/u_-$, \eqref{nc:wronskian} becomes
\begin{equation}\label{nc:axial-equation}
 (a_*u_-^2\varphi')'=a_*u_-f_1,\qquad
 \varphi(-T)=\varphi(0)=0 .
\end{equation}
To compare both signs of $\varphi$, put
\[
 \varphi_*(\tau):= C\int_{-T}^\tau\frac{1}{(a_*u_-^2)(v)}
                  \int_v^0 a_*u_- S_1\,du\,dv ,
\]
where $C$ is chosen so that $|f_1|\le C S_1$.
Then $\varphi_*\ge0$ at both endpoints and
\[
 \big(a_*u_-^2(\varphi_*\pm\varphi)'\big)'
 =a_*u_-(-C S_1\pm f_1)\le0.
\]
Thus $|\varphi|\le\varphi_*$ by the maximum principle.
By \eqref{nc:axial-jacobi} and \eqref{nc:tails} with $i=1$,
\[
 \int_v^0 a_*u_- S_1\,du\le C(a_*W_1/Z)(v).
\]
Since $u_-^{-2}\asymp Z^2$ and $Z$ is increasing, \eqref{nc:tail-left}
now gives
\begin{equation}\label{nc:axial-comparison}
 |\varphi(\tau)|\le\varphi_*(\tau)
 \le C\int_{-T}^\tau Z(v)W_1(v)\,dv\le C Z(\tau)W_1(\tau).
\end{equation}
Multiplying by $u_-$ gives $|v_1|\le CW_1$.

\smallskip\noindent
\textit{The mean and first harmonic on the cap.}
We next determine $c_0,c_1$ from the values of $v_i,v_i'$ at
the edge of the round part of the cap. By \eqref{nc:weight-ends}
and the bounds just proved, $|v_i|+|f_i|\le C\Lambda\varepsilon^2$
on $[-T,-T+1]$. The mean value theorem gives the same bound for
$|v_i'|$ at some point of this interval. On $[-T-1,-T+1]$,
$F_i=0$, $|f_i|\le C\Lambda\varepsilon^2$ and the coefficients
of $L_i$ are uniformly bounded. Applying Gronwall's inequality
to $(v_i,v_i')$ therefore gives
\[
 |v_i|+|v_i'|\le C\Lambda\varepsilon^2\qquad(-T-1\le\tau\le-T).
\]

For $\tau\le-T-1$, write $\Phi_i=\psi_i(t)\theta_n^i$ with
$\psi_0=(t^2-2)/(t^2+2)$ and $\psi_1=t/B$.
By \eqref{nc:kernel} and the round formula $L/q=\Delta_*+2n$,
\[
 L_i\psi_i=0,\qquad L_i v_i=f_i+c_i q\chi_*\psi_i .
\]
Here $a_*=(t/B)^{n-2}$, $q=t^2/B^2$ and $|\psi_i|\asymp t^i$.
The boundary term in \eqref{nc:wronskian} vanishes at $t=0$
since $v_i,v_i',\psi_i,\psi_i'$ are bounded and $a_*\to0$.
Consequently
\begin{equation}\label{nc:cap-limit}
 a_*\psi_i^2(v_i/\psi_i)'(\tau)
 =\int_{-\infty}^\tau a_*\psi_i(f_i+c_i q\chi_*\psi_i)\,du .
\end{equation}
At $\tau=-T-1$ the coefficient of $c_i$ on the right is
\[
 \int_0^{\sqrt2/e}(t/B)^n\chi_*(t)\psi_i(t)^2\,\frac{dt}{t}>0,
\]
independent of $j$. The left side is $O(\Lambda\varepsilon^2)$
by the bound on the transition band, as is the term with $f_i$
since $|f_i|\le C q\Lambda\varepsilon^2$ on the cap.
This proves $|c_i|\le C\Lambda\varepsilon^2$.
Using \eqref{nc:cap-limit} for all $\tau\le-T-1$ now gives
\[
 |(v_i/\psi_i)'|
 \le C\Lambda\varepsilon^2\,t^{-(n-2+2i)}
      \int_0^t x^{n+i}\,\frac{dx}{x}
 \le C\Lambda\varepsilon^2 t^{2-i}.
\]
At $t=\sqrt2/e$ we already know $|v_i/\psi_i|\le C\Lambda\varepsilon^2$.
Since $d\tau=dt/t$ and $2-i>0$, integration from $t$ to
$\sqrt2/e$ gives the same bound throughout the round part.
In particular, $|v_i|\le C\Lambda\varepsilon^2$ on the whole cap.

\smallskip\noindent
\textit{Spherical harmonics of degree at least two.}
The lowest eigenvalue of $-\Delta_\theta$ on this subspace is
$2n$. We show that $W_1$ is a positive barrier for $L_2$.
By \eqref{nc:coeffs}--\eqref{nc:deriv} and \eqref{nc:Q}, on the
half-neck we have
\begin{equation}\label{nc:barrier-rate}
 \frac{F'}{F}=b_F \zeta',\qquad
 b_F:=\begin{cases}
 \vartheta A_0&\text{if }F=Q,\\
 A_0+1&\text{if }F=UZ .
 \end{cases}
\end{equation}
Since $\sigma'\le0$ and $\vartheta<1$, in both cases
$b_F'\le0$ and $0<b_F\le A_0+1=(n-1)B_0$.
Also $2\sigma q\le\sigma\le B_0$ and
\[
 \zeta''+(b_F-A_0)(\zeta')^2\le \zeta''+(\zeta')^2
 =1-(2+\eta)U\le1
\]
by \eqref{nc:vprime}. Substituting \eqref{nc:barrier-rate}
into $L_2$ gives
\begin{equation}\label{nc:barrier}
 \begin{aligned}
 \frac{L_2 F}{F}
 &=b_F'\zeta'+b_F\big(\zeta''+(b_F-A_0)(\zeta')^2\big)+2n(\sigma q-B_0)\\
 &\le b_F-nB_0\le-B_0 .
 \end{aligned}
\end{equation}
On the cap the constant extension satisfies
$L_2 W_1=2n(\sigma q-B_0)W_1\le-c_*W_1$ since $q\le1/2$
and $\sigma,B_0\to1$ uniformly. Thus $L_2 W_1\le-c_* W_1$
on the whole half-cylinder, for some $c_*>0$ independent of
$j,\Lambda$. Since $\zeta'(-T)=\zeta'(0)=0$, the extension
is $C^1$ at $-T$ and $W_1'(0)=0$.

Put $\widehat w:=\Pi_{\ge2}w/W_1$. Since $w$ is continuous at the
pole and $W_1$ is constant there, $\langle\widehat w^2\rangle\to0$.
Extend $W_1$ evenly across $\tau=0$. By antipodal symmetry,
$\langle\widehat w^2\rangle$ is even there. At any positive
maximum of this function, differentiation and the eigenvalue
bound give
\[
 \langle\widehat w\widehat w'\rangle=0,\qquad
 \langle\widehat w\widehat w''\rangle
 \le-\langle(\widehat w')^2\rangle,\qquad
 \langle\widehat w\Delta_\theta\widehat w\rangle
 \le-2n\|\widehat w\|_2^2 .
\]
The first derivative of $\langle\widehat w^2\rangle$ is continuous
across $-T$ and vanishes at $0$, so at either point we may use a
one-sided second derivative. In the identity
\[
 L(W_1\widehat w)=W_1(\widehat w''+B_0\Delta_\theta\widehat w)
 +\left(2W_1'+\frac{a_*'}{a_*}W_1\right)\widehat w'
 +(L_0W_1)\widehat w ,
\]
the term with $\widehat w'$ vanishes after multiplication by
$\widehat w$ and averaging at the maximum. The angular term is
at most $-2nB_0 W_1\|\widehat w\|_2^2$. Since $L$ commutes
with $\Pi_{\ge2}$ and $\Pi_{\ge2}F_i=0$, we obtain
\begin{equation}\label{nc:higher-max}
 \begin{aligned}
 -C W_1\|\widehat w\|_2
 &\le\langle\widehat w\Pi_{\ge2}f\rangle
 =\langle\widehat w L(W_1\widehat w)\rangle\\
 &\le (L_2 W_1)\|\widehat w\|_2^2
 \le-c_*W_1\|\widehat w\|_2^2 .
 \end{aligned}
\end{equation}
Here $\|\Pi_{\ge2}f\|_2\le C W_1$ follows from $S_1\le C W_1$
on the half-neck and the bound for $f_\perp/q$ on the cap.
This proves $\|\Pi_{\ge2}w\|_2\le C W_1$ everywhere.

\smallskip\noindent
\textit{Interior estimates.}
We have proved $|\langle w\rangle|\le C W_0$ and
$\|w_\perp\|_2\le C W_1$ at each radius. To pass to H\"older
bounds we use the classical interior estimate on fixed coordinate
balls $D'\Subset D$,
\begin{equation}\label{nc:local-schauder}
 \|v\|_{C^{2,\gamma}(D')}
 \le C\left(\|v\|_{L^2(D)}+\|\mathcal L v\|_{C^{0,\gamma}(D)}\right)
\end{equation}
where $\mathcal L=L/q$ in the cap coordinates and $\mathcal L=L$
in product coordinates. This follows from the interior $W^{2,p}$
estimates and Sobolev embedding, iterated from $p=2$ until $p>n/2$
to bound the supremum, followed by the Schauder estimate
\cite[Chapters~6 and~9]{gt}. The constant is uniform for fixed
ellipticity and $C^{0,\gamma}$ coefficient bounds.

For $t<2$, \eqref{nc:weight-ends} gives
$W_i\asymp W_i(-T)\asymp\Lambda\varepsilon^2$. Integrating the
angular bounds with respect to $t^{n-1}dt$ and using the estimates
for $c_0,c_1$ gives
\begin{equation}\label{nc:capestimate}
 \|w\|_{L^2(t<2)}+|c_0|+|c_1|\le C\Lambda\varepsilon^2 .
\end{equation}
On this fixed ball $L/q$ converges smoothly to $\Delta_*+2n$
by Section~\ref{nc:radial} and \eqref{nc:L}. The right side of
\eqref{nc:proj} divided by $q$ is bounded in $C^{0,\gamma}$
by $C\Lambda\varepsilon^2$, since $q$ is bounded below on
$\sqrt2\le t\le2$ and $F_i/q=\chi_*\Phi_i$. Thus
\eqref{nc:local-schauder} and \eqref{nc:capestimate} give
$\|w\|_{C^{2,\gamma}(t\le7/4)}\le C\Lambda\varepsilon^2$.
This controls both projections on the cap and on a fixed collar.

On the remaining bands $L$ is uniformly elliptic with bounded
coefficient derivatives by \eqref{nc:neck-coeffs}--\eqref{nc:deriv}.
It commutes with angular averaging. For
$(v,i)=(\langle w\rangle,0),(w_\perp,1)$ on a slightly larger band
$D$ about $\tau$ we have
\[
 \|v\|_{L^2(D)}\le C W_i(\tau),\qquad
 \|Lv\|_{C^{0,\gamma}(D)}\le C S_i(\tau)\le C W_i(\tau).
\]
The first bound follows by integrating the angular $L^2$ estimates.
The second follows from \eqref{nc:proj}, since $F_0=F_1=0$
and the weights are comparable throughout $D$. Across $\tau=0$
use the antipodal extension of the equation and the data.
The number of charts needed for one band is bounded independently
of $T$. Applying \eqref{nc:local-schauder} and taking the supremum
over the band centers proves \eqref{nc:invbound}.
\end{proof}

\subsection{The nonlinear equation}\label{nc:contraction}

We now solve the projected equation
\begin{equation}\label{nc:c-problem}
 \mathcal G(\mathcal H,w)=c_0 F_0+c_1 F_1,\qquad
 \langle w'\rangle(-T)=w^{(1)}(-T)=0.
\end{equation}
By Lemma~\ref{nc:inverse}, it suffices to make the nonlinear
error small in $\mathcal B_0$, with a small Lipschitz constant
on the unit ball of $\mathcal B_2$. The two weights in
\eqref{nc:WS} differ by a factor of $Z$ in the term involving $U$.
We first estimate the error at the spherical mean of $w$.
We then add $\mathcal H$ and $w_\perp$, using the cancellation in
Lemma~\ref{nc:cancellation} at the radial input.

\begin{lemma}\label{nc:nonlinear}
For $\Lambda$ sufficiently large, choose $R,j_0,j$ as in
\eqref{nc:Qsmall}--\eqref{nc:Esmall}. Then \eqref{nc:c-problem}
has a unique solution $(w,c_0,c_1)$ with $\|w\|_{\mathcal B_2}\le1$.
The coefficients $c_0,c_1$ depend continuously on $(\alpha,b_1)$.
\end{lemma}

\begin{proof}
Define the nonlinear error by
\[
 \mathcal R(\mathcal H,w):=\mathcal G(\mathcal H,w)-Lw .
\]
On the half-neck, \eqref{nc:L} gives $\mathcal R(0,0)=0$
and $D_w\mathcal R(0,0)=0$.
For two inputs, let $\delta$ denote the first minus the second.
Integrating along the segment $(\mathcal H_u,\widetilde w_u)$
from the second input to the first gives
\begin{equation}\label{nc:increment}
 \delta\mathcal R=\int_0^1
 D\mathcal R(\mathcal H_u,\widetilde w_u)[\delta\mathcal H,\delta w]\,du .
\end{equation}

\smallskip\noindent
\textit{Uniform estimates on a band.}
Fix a band centered at $\tau\in[-T,0]$. To estimate a function
$F$ of $w$ and its Lipschitz constant together, write
\[
 |F|:=\sup_w\|F(w)\|+
 \sup_{w\ne v}\frac{\|F(w)-F(v)\|}{\|w-v\|_{\mathcal B_2}},
 \qquad \|w\|_{\mathcal B_2},\|v\|_{\mathcal B_2}\le1 .
\]
We use the local $C^{2,\gamma}$ norm for the inputs, the
$C^{0,\gamma}$ norm for the errors and coefficients, and the
corresponding operator norms for their derivatives. The product
rule for differences gives $|FG|\le C|F||G|$.
In \eqref{nc:increment}, both endpoints can depend on $w$.
We first take their difference at the same $w$ and then estimate
the resulting map in this norm. All weights on the right are
evaluated at the band center.
By \eqref{nc:WS} and the definition of $\mathcal B_2$,
\[
 |\langle w\rangle|\le2W_0,\qquad |w_\perp|\le2W_1,\qquad
 |\mathcal H|\le E .
\]
Since $U\le q$ and $Z$ is bounded, \eqref{nc:Qsmall}
and \eqref{nc:Efirst} give
\begin{equation}\label{nc:smallq}
 \frac{W_i}{q}\le\Lambda^{-2}Z^2+\Lambda^{-1}Z^i
 \le C\Lambda^{-1}Z^i\quad(i=0,1),\qquad
 \frac{E+W_0+W_1}{q}\le C/\Lambda .
\end{equation}

The main point is to track the powers of $q$, which can be
small on the neck. Let $\mathcal J$ denote the values and
derivatives of $\mathcal H,w$ through order two in cylinder
coordinates. In a product frame, apply $\exp(-\mathcal H/2)$
to the angular vectors to obtain a $g_{\mathrm{cyl}}$-orthonormal
frame. In this frame $W$ depends smoothly on $\mathcal J$,
$\zeta',\zeta''$ and the fixed frame coefficients.
At $\mathcal J=0$ the radial and tangential entries of $W$
are $\zeta''-q$ and $q$, respectively. By \eqref{nc:vprime},
\begin{equation}\label{nc:backspectrum}
 W(0)/q=\operatorname{diag}(-1-\eta+(2+\eta)\sigma,1,\ldots,1).
\end{equation}

Write $\widehat{\mathcal J}:=\mathcal J/q$. Integrating the
derivative of $W$ along the segment from $0$ to $\mathcal J$ gives
\[
 \frac{W(\mathcal J)-W(0)}q
 =\int_0^1 D_{\mathcal J}W(uq\widehat{\mathcal J})
                 [\widehat{\mathcal J}]\,du .
\]
The logarithmic derivatives of $q$ and $\sigma$ are bounded by
$q'=-\zeta'\zeta''$, \eqref{nc:vprime} and \eqref{nc:sigmaprime}.
Thus $q$ divided by its value at the band center and the reciprocal
of this ratio have uniformly bounded $C^{0,\gamma}$ norms.
By \eqref{nc:smallq}, on all segments used below we have
\begin{equation}\label{nc:normalized-W}
 \left|\frac Wq-\frac{W(0)}q\right|
 \le C|\widehat{\mathcal J}|
 \le C\frac{E+W_0+W_1}{q}\le C/\Lambda .
\end{equation}

Divide the numerator and denominator in \eqref{nc:G} by
$q^k$ and $q^{k-1}$, respectively. Since
$e^{-2k\zeta}=\sigma q^k$ by \eqref{nc:coeffs}, we obtain
\[
 \frac{\mathcal G}q
 =\frac{\sigma_k(W/q)-\binom nk\sigma e^{-2kw}}
 {(1-\chi_1)\binom{n-1}{k-1}+\chi_1\sigma_{k-1}(W_T/q)} .
\]
By \eqref{nc:normalized-W}, $W_T/q=I+O(\Lambda^{-1})$.
Thus the denominator is at least $\frac12\binom{n-1}{k-1}$ for
large $\Lambda$. The integral formula for $W/q$ shows that
differentiating in $\widehat{\mathcal J}$ introduces no negative
powers of $q$. Consequently $\mathcal G/q$ and its first four
derivatives in $\widehat{\mathcal J}$ are uniformly bounded,
with coefficients bounded in $C^{0,\gamma}$ on each band.

In particular, the second derivative is Lipschitz in the
normalized variables. Indeed, integrate the third derivative
along the segment between the inputs associated with $w$ and $v$.
The product estimate and \eqref{nc:smallq} give
\begin{align*}
 &\|D^2_{\widehat{\mathcal J}}(\mathcal G/q)(\widehat{\mathcal J}(w))
    -D^2_{\widehat{\mathcal J}}(\mathcal G/q)(\widehat{\mathcal J}(v))
                                                      \|_{0,\gamma;\tau}\\
 &\qquad\le C\|\widehat{\mathcal J}(w)-\widehat{\mathcal J}(v)\|_{0,\gamma;\tau}
 \le C\Lambda^{-1}\|w-v\|_{\mathcal B_2}.
\end{align*}
Since $q$ is independent of the inputs, each derivative in
$\mathcal J$ contributes a factor $q^{-1}$. Scaling back gives
\begin{equation}\label{nc:jet-bound}
 |D^2_{\mathcal J}\mathcal G|
 =\big|q^{-1}D^2_{\widehat{\mathcal J}}(\mathcal G/q)\big|
 \le C/q .
\end{equation}

\smallskip\noindent
\textit{The radial input.}
Using \eqref{nc:jet-bound} alone for the radial correction
would give an error of order $W_0^2/q$. The term
$\Lambda^{-2}U^2/q=\Lambda^{-2}U(1-\sigma)$ in this bound
lacks the integrable factor $G$ in \eqref{nc:source-weight}.
We use the exact radial linearization instead. At a radial input
$\phi:=u\langle w\rangle$, $0\le u\le1$, we claim that
\begin{equation}\label{nc:radialdiff}
 |D_w\mathcal R(0,\phi)|\le C(1+\sigma/q)W_0
\end{equation}
for variations in all directions. On bands meeting $t\le3$ this
follows from \eqref{nc:jet-bound}, since $q$ is bounded below there
and $D_w\mathcal R(0,0)=0$ by \eqref{nc:L}.
On the other bands, \eqref{nc:smallq} gives
\begin{align*}
 q_\phi-q&=-\zeta'\phi'-(\phi')^2/2,\qquad
 |q_\phi-q|\le CW_0,\qquad q_\phi\ge q/2,\\
 \sigma_\phi-\sigma
 &=\sigma\left(e^{-2k\phi}(q/q_\phi)^k-1\right),\qquad
 |\sigma_\phi-\sigma|\le C\sigma W_0/q .
\end{align*}
These bounds include the Lipschitz constants, since
$|(q_\phi-q)/q|\le CW_0/q$ and $q_\phi/q$ stays away from zero.
Subtracting \eqref{nc:L} from \eqref{nc:linu} gives, for any $v$,
\begin{align*}
 D_w\mathcal R(0,\phi)[v]
 &=-\big((A_\phi-A_0)\zeta'+A_\phi\phi'\big)v'
     +(B_\phi-B_0)\Delta_\theta v\\
 &\quad+2n(\sigma_\phi q_\phi-\sigma q)v .
\end{align*}
The coefficient of $v''$ is one in both operators. Moreover,
\eqref{nc:neck-coeffs} gives
\[
 |A_\phi-A_0|+(n-1)|B_\phi-B_0|
 \le C|\sigma_\phi-\sigma|\le C\sigma W_0/q.
\]
Writing $\sigma_\phi q_\phi-\sigma q
=(\sigma_\phi-\sigma)q_\phi+\sigma(q_\phi-q)$ bounds the
zeroth order coefficient by $C\sigma W_0$. This proves
\eqref{nc:radialdiff} for arbitrary $v$. The division by
$\sigma_{k-1}(W_T)$ in \eqref{nc:G} is what removes $\phi''$
from the angular coefficient.

\smallskip\noindent
\textit{The nonradial and odd parts.}
We need two differences of $\mathcal R$. Subtracting its value
at $(0,\langle w\rangle)$ isolates the contribution of the
metric perturbation and $w_\perp$. Subtracting its value at
$(\iota^*\mathcal H,w\circ\iota)$, where $\iota(y',y_n):=(y',-y_n)$,
isolates the odd part needed for the translation projection.
Indeed, $\iota$ preserves the radius, so \eqref{nc:G} and
\eqref{nc:L} give
\[
 \mathcal R(\iota^*\mathcal H,w\circ\iota)
 =\mathcal R(\mathcal H,w)\circ\iota .
\]
Thus the two differences in \eqref{nc:increment} are
\[
 \mathcal R(\mathcal H,w)-\mathcal R(0,\langle w\rangle)
 \quad\text{and}\quad 2\mathcal R^- .
\]
In both comparisons the mean stays fixed along the segment, so
\[
 |\widetilde w_u-\langle w\rangle|+|\delta w|\le CW_1,\qquad
 |\mathcal H_u|\le CE .
\]
In the metric derivative we restrict to directions satisfying
\eqref{nc:tt}, a linear condition preserved by $\iota^*$.
Lemma~\ref{nc:cancellation} gives
$D_{\mathcal H}\mathcal R(0,\langle w\rangle)=0$ on this subspace.
Since $D^2\mathcal R=D^2\mathcal G$, integrate \eqref{nc:jet-bound}
from $(0,\langle w\rangle)$ to $(\mathcal H_u,\widetilde w_u)$
to obtain
\begin{equation}\label{nc:angular-diff}
 \begin{aligned}
 &|D_{\mathcal H}\mathcal R(\mathcal H_u,\widetilde w_u)|
 +|D_w\mathcal R(\mathcal H_u,\widetilde w_u)
       -D_w\mathcal R(0,\langle w\rangle)|\\
 &\hspace{35mm}\le C(E+W_1)/q .
 \end{aligned}
\end{equation}
Using \eqref{nc:angular-diff} in \eqref{nc:increment} gives
\[
 |\delta\mathcal R-D_w\mathcal R(0,\langle w\rangle)[\delta w]|
 \le C\frac{E+W_1}{q}\big(|\delta\mathcal H|+|\delta w|\big).
\]
By \eqref{nc:radialdiff} the term subtracted on the left is
bounded by $C(1+\sigma/q)W_0W_1$. On the right we use
$|\delta w|\le CW_1$ and bound $W_1|\delta\mathcal H|$ by
$CEW_1$. We keep $E|\delta\mathcal H|$ to exploit the smaller
odd part of the metric. Thus
\begin{equation}\label{nc:raw}
 |\delta\mathcal R|\le C\left((1+\sigma/q)W_0W_1
 +\frac{(E+W_1)W_1}{q}+\frac{E|\delta\mathcal H|}{q}\right).
\end{equation}

\smallskip\noindent
\textit{Comparison with the source weights.}
We first estimate the terms common to both differences.
By \eqref{nc:coeffs}, $U=q(1-\sigma)$ gives
$(1+\sigma/q)U\le q+\sigma(1-\sigma)\le G$.
Expanding $W_0 W_i$ by \eqref{nc:WS} and using
$Q/q\le\Lambda^{-3}Z^2$ from \eqref{nc:Qsmall}, we get, for $i=0,1$,
\begin{align*}
 (1+\sigma/q)W_0W_i
 &\le C\left(\Lambda^2Q^2/q+UQ/q+\Lambda^{-2}UZ^iG\right)\\
 &\le C\left(Z^2Q+\Lambda^{-2}UZ^iG\right).
\end{align*}
Here $Z^2\le CZ^i G$ since $Z\le G$ and $Z\le C$.
Also, by \eqref{nc:Efirst} and \eqref{nc:smallq},
\[
 (E+W_1)W_1/q\le C\Lambda^{-1}ZW_1
 \le C\left(ZQ+\Lambda^{-2}UZG\right).
\]
Finally, \eqref{nc:Esmall} bounds $E^2/q$ by
$C(Q+\Lambda^{-2}UZG)$. In the reflected difference
$|\delta\mathcal H|=2|\mathcal H^-|\le CE\min(1,\rho_j Z/\ell)$
by \eqref{nc:Ecrit}. Thus for the reflected difference alone,
\[
 \frac{E|\delta\mathcal H|}{q}
 \le C\min(1,\rho_j Z/\ell)Q+C\Lambda^{-2}UZG .
\]
The other two terms in \eqref{nc:raw} already have a factor
$Z$ multiplying $Q$. Indeed $Z^2\le C Z$ and
$Z\le C\min(1,\rho_j Z/\ell)$ since $\rho_j/\ell=|p_1|/(2d_j)$
is bounded below. In particular, we have used only the bound for $w_\perp$,
without assuming any extra decay of $w^-$ as $\rho_j\to0$.

On the half-neck $\mathcal R(0,0)=0$. Integrating
\eqref{nc:radialdiff} along $u\langle w\rangle$ therefore gives
\[
 |\mathcal R(0,\langle w\rangle)|
 \le C(1+\sigma/q)W_0^2 .
\]
Using the preceding weight estimates here and in the two
applications of \eqref{nc:raw}, we obtain
\begin{align}
 |\mathcal R(0,\langle w\rangle)|
 &\le C(Q+\Lambda^{-2}UG),\label{nc:refined-radial}\\
 |\mathcal R(\mathcal H,w)-\mathcal R(0,\langle w\rangle)|
 &\le C(Q+\Lambda^{-2}UZG),\label{nc:refined}\\
 |\mathcal R^-|
 &\le C\big(\min(1,\rho_j Z/\ell)Q+\Lambda^{-2}UZG\big).
 \label{nc:odd-tail}
\end{align}
Since $\mathcal R(0,\langle w\rangle)$ is radial, only the
difference in \eqref{nc:refined} contributes to $\mathcal R_\perp$.
Thus \eqref{nc:refined-radial}, \eqref{nc:refined} and
\eqref{nc:source-weight} give
\[
 |\langle\mathcal R\rangle|\le C S_0/\Lambda,\qquad
 |\mathcal R_\perp|\le C S_1/\Lambda .
\]
We will use \eqref{nc:odd-tail} in Section~\ref{nc:projection}.

\smallskip\noindent
\textit{Estimates on the cap.}
Here the source norm controls $\mathcal R/q$ in the $y$ coordinates.
On $t\le\sqrt2/e$ formula \eqref{nc:pole} contains no division
by a vanishing coefficient. On $\sqrt2/e\le t\le\sqrt2$ we have
$q\ge c>0$ and $\chi_1=0$. Thus $\mathcal G/q$ is uniformly
smooth in the unscaled jets on the whole cap. At $(0,0)$ both $\mathcal R/q$ and its $w$ derivative
vanish on the round part and are $O(\mathfrak m)$ on the
transition band by \eqref{nc:L}. Its metric derivative in directions satisfying
\eqref{nc:tt} vanishes throughout the cap by
Lemma~\ref{nc:cancellation} and continuity at the pole.
By \eqref{nc:Hcrit-limits}, \eqref{nc:Hcrit-odd} and
\eqref{nc:weight-ends},
\[
 \|\mathcal H(\ell\,\cdot)\|_{2,\gamma;{\rm cap}}\le C\varepsilon,\qquad
 \|w\|_{2,\gamma;{\rm cap}}\le C\max_i W_i(-T)
                     \le C\Lambda\varepsilon^2 .
\]
Taylor's formula now gives
\[
 \|\mathcal R/q\|_{0,\gamma;{\rm cap}}
 \le C\big(\mathfrak m(1+\Lambda\varepsilon^2)
      +(\varepsilon+\Lambda\varepsilon^2)^2\big)
 \le C\varepsilon^2
\]
by \eqref{nc:mratio} and $\Lambda\varepsilon\le1$ for large $j$.
The term $\mathcal G(0,0)/q$ cancels in the difference between
two inputs in the ball. Integrating the $w$ derivative gives
\begin{align*}
 \left\|\frac{\mathcal R(\mathcal H,w)-\mathcal R(\mathcal H,v)}q
          \right\|_{0,\gamma;{\rm cap}}
 &\le C(\mathfrak m+\varepsilon+\Lambda\varepsilon^2)
            \|w-v\|_{2,\gamma;{\rm cap}}\\
 &\le C\varepsilon^2\|w-v\|_{\mathcal B_2}.
\end{align*}
Divide both cap estimates by $W_i(-T)\asymp\Lambda\varepsilon^2$.
Since the angular projections are bounded on the cap, combining
these bounds with those on the half-neck gives
\begin{equation}\label{nc:contract}
 \sup_{\|w\|_{\mathcal B_2}\le1}\|\mathcal R(\mathcal H,w)\|_{\mathcal B_0}
 +\operatorname{Lip}_{\mathcal B_2\to\mathcal B_0}(\mathcal R)
 \le C/\Lambda
\end{equation}
on the closed unit ball, with $C$ independent of $\Lambda$.

\smallskip\noindent
\textit{The fixed point.}
Given $w$ in this ball, apply Lemma~\ref{nc:inverse} to
$f=-\mathcal R(\mathcal H,w)$ and denote the output by
$(v,c_0,c_1)$. Then
\[
 Lv=-\mathcal R(\mathcal H,w)+c_0F_0+c_1F_1 .
\]
Applying \eqref{nc:invbound} to this equation and to the
difference of two such equations, we obtain from
\eqref{nc:contract}
\[
 \|v\|_{\mathcal B_2}
   +\frac{|c_0|+|c_1|}{\Lambda\varepsilon^2}\le\frac C\Lambda,
 \qquad
 \|v-\widetilde v\|_{\mathcal B_2}
 \le\frac C\Lambda\|w-\widetilde w\|_{\mathcal B_2}.
\]
For large $\Lambda$ and then large $j$ the map $w\mapsto v$
is a contraction of the closed unit ball into itself. Its
fixed point solves \eqref{nc:c-problem}. Conversely, every
solution in the ball gives a fixed point by uniqueness in
Lemma~\ref{nc:inverse}. At the fixed point, the first estimate
and $W_i(-T)\asymp\Lambda\varepsilon^2$ give
\begin{align}
 \|w\|_{\mathcal B_2}&\le C/\Lambda,\label{nc:fixed}\\
 \|w\|_{2,\gamma;{\rm cap}}+|c_0|+|c_1|
 &\le C\varepsilon^2 .\label{nc:fixed-cap}
\end{align}

\smallskip\noindent
\textit{Continuity in the parameters.}
Fix $j$ and take a convergent sequence of parameters $(\alpha,b_1)$.
Use the moving coordinates \eqref{nc:axischart} to work on one
standard sphere. By \eqref{nc:mass-param}, the smaller simple root $\zeta_-$
varies smoothly with $\alpha$. The solution of \eqref{nc:ode}
starting at $(\zeta_-,0)$ depends smoothly on these data. At the next turning point
$\zeta''\ne0$, so the equation $\zeta'=0$ determines its time $T$
continuously by the implicit function theorem. Hence $\ell$ and
the cutoffs in $t$ vary continuously as well. For the metric
coefficients use the smoothness of the fixed background under the
rotations in \eqref{nc:axischart}.
For fixed $j$ the norms of $\mathcal B_2$ are locally uniformly
equivalent to the usual $C^{2,\gamma}$ norm. Thus \eqref{nc:fixed}
and \eqref{nc:fixed-cap} give a subsequence along which $w$
converges in $C^{2,\gamma'}$ for $0<\gamma'<\gamma$ and
$c_0,c_1$ converge. Using \eqref{nc:pole} at the poles, we can pass to the limit
in \eqref{nc:c-problem} divided by $q$ and in both conditions
at $-T$.

To check the unit ball condition, use the fixed $y$ domain on
the cap. For each limiting band, choose centers with the same
ratio $-\tau/T$. The endpoints of the truncated bands converge,
so every pair of distinct points of the limiting band is a limit
of pairs in the moving bands. Passing to the limit in the
H\"older quotients and then taking the supremum proves lower
semicontinuity of the norms. The weights converge at these
centers and stay positive. Thus the limit lies in the closed
unit ball. Uniqueness identifies every subsequential limit,
which proves continuity of $c_0,c_1$.
\end{proof}

\subsection{Regularity and admissibility}

We first check ellipticity at the solution of
\eqref{nc:c-problem}. On the half-neck the principal coefficients of
$D_w\mathcal G(\mathcal H,w)$ differ from those of $L$ by at most
\[
 C(E+W_0+W_1)/q\le C/\Lambda
\]
by \eqref{nc:jet-bound} and \eqref{nc:smallq}.
Since $B_0\ge(1+\eta)/(n-1)$ by \eqref{nc:neck-coeffs}, ellipticity
is preserved for large $\Lambda$. On the round part of the cap,
\eqref{nc:pole} gives $D_w(\mathcal G/q)(0,0)=\Delta_*+2n$,
including at $t=0$. On the transition band $q$ is bounded below,
and $L/q$ and $D_w(\mathcal G/q)(0,0)$ both differ from
$\Delta_*+2n$ by $O(\mathfrak m)$ in their coefficients. By
\eqref{nc:Hcrit-limits}, \eqref{nc:Hcrit-odd} and \eqref{nc:fixed-cap}
the further change at $(\mathcal H,w)$ is $O(\varepsilon)$ on
the entire cap. Thus the equation divided by $q$ is elliptic
in a neighborhood of the solution. The right side
$\sum_i c_i F_i/q$ is smooth even at the poles.

Fix $j$. Since the equation is smooth and elliptic near the
$C^{2,\gamma}$ solution, the classical interior estimates imply
$w\in C^\infty$. Indeed, subtracting the equation at two nearby
points of a chart and dividing by their separation gives a linear
equation for each difference quotient of $w$. Its coefficients
are averages of the derivatives of the operator along the
segment joining the two sets of values of $(x,w,Dw,D^2w)$.
On a smaller chart the segment stays in the elliptic region.
The coefficients and right-hand side are bounded in $C^{0,\gamma}$
independently of the separation. The interior Schauder estimate
\cite[Chapter~6]{gt} gives a uniform $C^{2,\gamma}$ bound for the
difference quotients since $Dw$ is bounded. Thus $w\in C^{3,\gamma}$,
and differentiating the equation and iterating gives smoothness.

For admissibility we first work on the cap. Under $x=\ell y$,
\eqref{nc:metric} gives
\[
 g=e^{-2w}e^{-2(\zeta-\log(B/t))}B^{-2}\exp(\mathcal H(\ell y)).
\]
Here $e^{-2(\zeta-\log(B/t))}$ equals one near the pole and is
$1+O_{C^2}(\mathfrak m)$ on the transition band by
Section~\ref{nc:radial}. By \eqref{nc:Hcrit-limits},
\eqref{nc:Hcrit-odd} and \eqref{nc:fixed-cap}, $g\to g_*$
in $C^2$ on the whole cap. Hence $g^{-1}A_g\to I$ there, and
the same holds on the opposite cap by antipodal symmetry.

On the half-neck we use \eqref{nc:normalized-W} for the first
$k-1$ inequalities in \eqref{intro:cone}. The last one will
follow directly from the equation, since $\sigma$ can tend to
zero. For $1\le m<k$, the products defining $\sigma_m(W(0)/q)$
either omit the radial eigenvalue or contain it once.
By \eqref{nc:backspectrum} this gives
\begin{align*}
 \frac{\sigma_m(W(0)/q)}{\binom nm}
 &=\frac{n-m}{n}+\frac mn\big(-1-\eta+(2+\eta)\sigma\big)\\
 &=1-\frac mk(1-\sigma)\ge\frac1k ,
\end{align*}
where $2+\eta=n/k$. Since $W(0)/q$ is bounded,
\eqref{nc:normalized-W} implies
$\sigma_m(W/q)/\binom nm\ge1/(2k)$ for large $\Lambda$.
For $m=k$ the same calculation gives only $\sigma$ at the
unperturbed metric. Instead, $F_0=F_1=0$ on the half-neck by
the support of $\chi_*$. The denominator in \eqref{nc:G} is
positive, so \eqref{nc:c-problem} gives
\[
 \sigma_k(g^{-1}A_g)=e^{2k(\zeta+w)}\sigma_k(W)=\binom nk .
\]
Since $g^{-1}A_g=e^{2(\zeta+w)}q(W/q)$ with a positive scalar
factor, all the inequalities in \eqref{intro:cone} hold on
the half-neck. By antipodal symmetry the metric is $k$-admissible
on the entire sphere.

\section{The two projections and noncompactness}\label{nc:projection}

\subsection{The leading terms of the projections}

It remains to choose $\alpha$ and $b_1$ so that both coefficients
in \eqref{nc:c-problem} vanish. The mass of the radial solution
contributes only to the scale projection. The metric perturbation
contributes to both projections, at order $\varepsilon^2$ in the
first and $\varepsilon^2\rho_j$ in the second.

Recall $p=n-1$ and the definitions of $H,Y,\rho_j,\rho$ in
\eqref{nc:profiles} and \eqref{nc:odd-size}. In terms of the
quadratic forms \eqref{nc:F}, set
\begin{equation}\label{nc:projection-limits}
 \begin{aligned}
 \mathcal P_0&:=\alpha^2\big(\mathcal F_0(H)
                 +4b_1^2\rho^2\mathcal F_0(Y)\big),\\
 \mathcal P_1&:=2b_1\alpha^2 D\mathcal F_1(H)[Y].
 \end{aligned}
\end{equation}
Since $\rho=0$ in the transverse case, the term involving
$\mathcal F_0(Y)$ occurs only for $(k,n)=(27,63)$.

\begin{lemma}\label{nc:reduction}
Let $c_0,c_1$ be the coefficients in Lemma~\ref{nc:nonlinear}.
Uniformly for $(\alpha,b_1)\in[\alpha_-,1]\times[-b_0,b_0]$,
where $0<b_0\le1/2$, we have
\begin{align}
 -2p c_0\int_{\mathbb R^n}\chi_*\Phi_0^2\,dv_*
 &=\varepsilon^2\mathcal P_0+
   \frac{2p|\mathbb S^{n-1}|}{k}\mathfrak m\notag\\
 &\quad+O(\Lambda^{-2}\mathfrak m)+o_\Lambda(\varepsilon^2),
             \label{nc:end-scale}\\
 -2p c_1\int_{\mathbb R^n}\chi_*\Phi_1^2\,dv_*
 &=\varepsilon^2\rho_j\mathcal P_1+o_\Lambda(\varepsilon^2\rho_j).
             \label{nc:end-translation}
\end{align}
The constant in $O(\Lambda^{-2}\mathfrak m)$ is independent of
$\Lambda$, and $o_\Lambda(1)\to0$ as $j\to\infty$ for fixed $\Lambda$.
\end{lemma}

\begin{proof}
Fix $\Lambda$ sufficiently large, then $R$ small and $j_0$
large as in Lemma~\ref{nc:nonlinear}. We work on the half $r\le1$ and use the solution of that lemma.
Recall from \eqref{nc:ell} that
\[
 r=e^\tau=\ell t,\qquad \tau+T=\log(t/\sqrt2),\qquad
 \partial_\tau=t\partial_t.
\]
Thus the transition band $-T-1\le\tau\le-T$ corresponds to
the fixed annulus $\sqrt2/e\le t\le\sqrt2$.

\smallskip\noindent
\textit{Testing the projected equation.}
We extend the two solutions of the linearized equation on the
half-neck to the cap using the interpolated profile. Set
\begin{equation}\label{nc:tests}
 \Psi_0:=\zeta',\qquad \Psi_1:=\ell e^{-\tau}(1+\zeta')\theta_n .
\end{equation}
A translation by $\xi e_n$ in $y$ translates $x$ by
$\ell\xi e_n$, which accounts for the factor $\ell$ in $\Psi_1$.
On the round part of the cap,
\[
 \zeta'=t\partial_t\log(B/t)=\Phi_0,\qquad
 \ell e^{-\tau}(1+\zeta')=\frac{1+\Phi_0}{t}=\frac tB ,
\]
so $\Psi_i=\Phi_i$ by \eqref{dim:tests}. There $L\Psi_i=0$ by
\eqref{nc:kernel} and $L/q=\Delta_*+2n$. On the transition band
the profile differs from $\log(B/t)$ by $O(\mathfrak m)$ in
$C^3$. Thus $\Psi_i-\Phi_i=O(\mathfrak m)$ in $C^2$ and
$L\Psi_i=O(\mathfrak m)$ by \eqref{nc:L}.
On the half-neck, $\Delta_\theta\theta_n=-(n-1)\theta_n$.
By \eqref{nc:radial-jacobi}, \eqref{nc:axial-jacobi} and
$Z\asymp r$ from \eqref{nc:comp},
\[
 L\Psi_i=0,\qquad |\Psi_0|\le1,\qquad
 |\Psi_1|\le 2\ell/r\le C\ell/Z .
\]

Unless otherwise indicated, integrals in this proof are over
$(-\infty,0]\times\mathbb S^{n-1}$ with measure $a_*\,d\tau\,d\theta$.
We separate the error of the interpolated radial profile from
the effect of the perturbation by setting
\[
 \mathcal R_*:=\mathcal R(\mathcal H,w)-\mathcal G(0,0)
   =\mathcal G(\mathcal H,w)-Lw-\mathcal G(0,0).
\]
On the support of $\chi_*$, we have $\Psi_i=\Phi_i$,
$F_i=q\chi_*\Phi_i$ and
\[
 a_*q\,d\tau\,d\theta=(t/B)^n\frac{dt}{t}\,d\theta=dv_* .
\]
The mixed integral vanishes by \eqref{nc:D}. Testing
\eqref{nc:c-problem} against $\Psi_i$ therefore gives
\begin{equation}\label{nc:pairing}
 c_i\int_{\mathbb R^n}\chi_*\Phi_i^2\,dv_*
 =\int\Psi_i Lw+\int\Psi_i\mathcal G(0,0)+\int\Psi_i\mathcal R_* .
\end{equation}

\smallskip\noindent
\textit{The linear term.}
The angular part of $L$ is self-adjoint on each sphere. Integrating
the radial term in \eqref{nc:L} by parts twice on $\tau\le0$ gives
\begin{equation}\label{nc:green-pair}
 \int\Psi_i Lw=\int w L\Psi_i+
 a_*(0)\int_{\mathbb S^{n-1}}(\Psi_i w'-w\Psi_i')(0,\theta)\,d\theta .
\end{equation}
The pole term vanishes since $a_*=O(t^{n-2})$ and the functions
are smooth in $y$. On the transition band $w=O(\varepsilon^2)$
by \eqref{nc:fixed-cap}. The band has bounded measure, so
$\int wL\Psi_i=O(\mathfrak m\varepsilon^2)$.

At $\tau=0$, $\zeta'=0$ and $q=1/2$. By antipodal symmetry
$w(0,\theta)$ is even and $w'(0,\theta)$ is odd under
$\theta\mapsto-\theta$. For $i=0$ we have $\Psi_0(0)=0$ and $\Psi_0'(0)=\zeta''(0)$.
For $i=1$ we have $\Psi_1(0)=\ell\theta_n$, and $\Psi_1'(0)$
is a multiple of $\theta_n$, so its product with $w(0,\cdot)$
has zero mean. Thus \eqref{nc:tests} and \eqref{12132011} give
\[
 \langle\Psi_i w'-w\Psi_i'\rangle(0)
 =\begin{cases}
 -\zeta''(0)\langle w\rangle(0) & i=0,\\
 \ell\langle\theta_n w'\rangle(0) & i=1 .
 \end{cases}
\]
Here $\sigma(0)\to0$, so $U(0)\to1/2$, $a_*(0)\asymp\mathfrak m$
and $|\zeta''(0)|\le C$ by \eqref{nc:coeffs} and \eqref{nc:vprime}.
Since $W_i(0)\le C/\Lambda$ by \eqref{nc:weight-ends},
\eqref{nc:fixed} gives
$|w(0,\theta)|+|w'(0,\theta)|\le C/\Lambda^2$.
Substitution in \eqref{nc:green-pair} yields
\begin{equation}\label{nc:linear-pair}
 \left|\int\Psi_i Lw\right|
 \le C\mathfrak m(\varepsilon^2+\Lambda^{-2}\ell^i).
\end{equation}

\smallskip\noindent
\textit{The contribution of the mass.}
The second integral in \eqref{nc:pairing} is supported on the
transition band. We compute it from the change in the first
integral \eqref{nc:mass} across this band. When $\mathcal H=w=0$,
the tangential block is $qI$ and the radial entry is $\zeta''-q$.
Expanding the numerator in \eqref{nc:G} along this entry gives
\[
 q^{k-1}\mathcal G(0,0)
 =q^{k-1}(\zeta''+\eta q)-(2+\eta)e^{-2k\zeta} .
\]
Using $q'=-\zeta'\zeta''$, $s=k\eta$ and $n=s+2k$, we get
\begin{align*}
 \big(e^{-s\zeta}q^k-e^{-n\zeta}\big)'
 &=-k\zeta'e^{-s\zeta}
    \big(q^{k-1}\zeta''+\eta q^k-(2+\eta)e^{-2k\zeta}\big)\\
 &=-k\zeta'a_*\mathcal G(0,0).
\end{align*}
The expression being differentiated is zero on the round part
of the cap and equals $\mathfrak m$ on the half-neck by
\eqref{nc:mass}. Since $\Psi_0=\zeta'$ and $\Psi_1$ is odd in
$\theta_n$, integration gives
\begin{align}
 \int\Psi_0\mathcal G(0,0)&=-\frac{|\mathbb S^{n-1}|}{k}\mathfrak m,\label{nc:mass-pair}\\
 \int\Psi_1\mathcal G(0,0)&=0 .\label{nc:mass-odd}
\end{align}

\smallskip\noindent
\textit{The quadratic term on a fixed ball.}
Fix $T_0>3$. In the local expansions below we evaluate
$\mathcal H,w$ at $x=\ell y$ and take derivatives in $y$.
This change of variables preserves \eqref{nc:tt}.
On $\sqrt2\le t\le T_0$ the variable $\tau+T$ stays in a fixed
interval. We have $\zeta(-T)=(\log 2)/2+O(\mathfrak m)$ and
$\zeta'(-T)=0$. By smooth dependence in
\eqref{nc:ode} the profile differs from $\log(B/t)$ by
$O_{T_0}(\mathfrak m)$ in $C^3$ on this annulus.
In particular $q$ and $a_*$ are bounded above and below by
positive constants depending on $T_0$. By \eqref{nc:Q},
\eqref{nc:coeffs} and \eqref{nc:mratio},
\[
 Q+\Lambda^{-2}UZ^i\le C_{T_0}(\varepsilon^2+\Lambda^{-2}\mathfrak m)
 \le C_{T_0}\varepsilon^2 .
\]
The left side is $W_i/\Lambda$ by \eqref{nc:WS}.
The cylinder norms and the $y$ norms are equivalent on this
annulus with constants depending on $T_0$. Combining
\eqref{nc:fixed} and \eqref{nc:fixed-cap} with
\eqref{nc:Hcrit-limits} and \eqref{nc:Hcrit-odd} gives
\[
 \|\mathcal H\|_{C^{2,\gamma}(t\le T_0)}\le C_{T_0}\varepsilon,\qquad
 \|w\|_{C^{2,\gamma}(t\le T_0)}\le C_{T_0}\varepsilon^2 .
\]

We now expand the third integrand in \eqref{nc:pairing}.
The preceding bounds show that it suffices to keep the terms
quadratic in $\mathcal H$. More precisely,
\begin{equation}\label{nc:local-taylor}
 \frac{\mathcal R_*}{q}
     =S\big(\mathcal H(\ell\,\cdot)\big)+O_{T_0}(\varepsilon^3).
\end{equation}
Here $S$ is given by \eqref{nc:SK} in the $y$ coordinates.
The formula uses only the tensor and its first two derivatives,
so it applies locally to $\mathcal H(\ell\,\cdot)$ by \eqref{nc:tt}.

On the round part of the cap use \eqref{nc:pole} to divide
by $q$, including at $t=0$. On the rest of the ball both $q$
and the denominator in \eqref{nc:G} stay bounded below for
large $j$. Thus $\mathcal G/q$ has bounded derivatives through
order three in the second order jets of $\mathcal H,w$, with
bounds depending on $T_0$.
The constant term was subtracted in the definition of
$\mathcal R_*$, and the linear term in $\mathcal H$ vanishes by
Lemma~\ref{nc:cancellation}. Taylor's formula gives
\[
 \frac{\mathcal R_*}{q}
 =\frac{(D_w\mathcal G(0,0)-L)w}{q}
   +\frac{D^2_{\mathcal H}\mathcal G(0,0)[\mathcal H,\mathcal H]}{2q}
   +O_{T_0}(\varepsilon^3).
\]
Indeed the mixed product is $O_{T_0}(\varepsilon^3)$ and the
term quadratic in $w$ is $O_{T_0}(\varepsilon^4)$.
The first term on the right is supported on the transition
band and is $O_{T_0}(\mathfrak m\varepsilon^2)$ by the estimate
following \eqref{nc:L}. Replacing the profile by $\log(B/t)$
in the second term also costs $O_{T_0}(\mathfrak m\varepsilon^2)$
by the profile estimates above. Both errors are
$O_{T_0}(\varepsilon^4)$ by \eqref{nc:mratio}.

For the round profile we have $e^{-2\zeta}=q$. At $(\xi H,0)$
the metric in \eqref{nc:metric} becomes $K_\xi=B^{-2}\exp(\xi H)$,
so \eqref{inner:raise} gives $W=qK_\xi^{-1}A_{K_\xi}$.
The numerator in \eqref{nc:G} vanishes to order at least two
in $\xi$ by \eqref{nc:TK}. Hence the coefficient of $\xi^2$ in
the quotient uses only the denominator at $\xi=0$. There
$W_T=qI$, so both terms in the interpolation have the same
factor $\binom{n-1}{k-1}q^{k-1}$. By \eqref{nc:SK},
\[
 [\xi^2]\frac{\mathcal G(\xi H,0)}q
 =\frac{q^k[\xi^2]\sigma_k(K_\xi^{-1}A_{K_\xi})}
        {q\binom{n-1}{k-1}q^{k-1}}=S(H).
\]
Applying this computation with $\mathcal H(\ell\,\cdot)$ in
place of $H$ proves \eqref{nc:local-taylor}.

\smallskip\noindent
\textit{The odd part.}
In the transverse case $\rho_j\to0$, so a remainder
$o_\Lambda(\varepsilon^2)$ by itself would not suffice for the
translation projection. By \eqref{nc:amplitude}, \eqref{nc:period}
and \eqref{nc:odd-size}, $\nu\ge d\ge4$ and
\[
 \frac{\varepsilon}{\rho_j}
 =\frac{2\Lambda d_j\lambda^\nu}{|p_1|\ell}
 \le C\Lambda d_j\lambda^{\nu-1}\longrightarrow0 .
\]
This convergence is uniform on the rectangle for fixed $\Lambda$.
In particular the cubic error in \eqref{nc:local-taylor} is
$o_\Lambda(\varepsilon^2\rho_j)$ on each fixed ball.

In the next calculation $\mathcal H^\pm$ are evaluated at $\ell y$.
Reflection in $y_n$ preserves $g_*$, so \eqref{nc:SK} commutes
with pullback by this reflection. Since $S$ is quadratic,
\[
 S(\mathcal H^+\pm\mathcal H^-)
 = S(\mathcal H^+)+S(\mathcal H^-)
       \pm DS(\mathcal H^+)[\mathcal H^-].
\]
Taking the half-sum and half-difference in \eqref{nc:local-taylor}
and dividing by the respective leading orders gives
\begin{align*}
 \frac{\mathcal R_*^+}{q\varepsilon^2}
 &= S\left(\frac{\mathcal H^+}{\varepsilon}\right)
   +\rho_j^2 S\left(\frac{\mathcal H^-}{\varepsilon\rho_j}\right)
   +O_{T_0}(\varepsilon),\\
 \frac{\mathcal R_*^-}{q\varepsilon^2\rho_j}
 &=DS\left(\frac{\mathcal H^+}{\varepsilon}\right)
     \left[\frac{\mathcal H^-}{\varepsilon\rho_j}\right]
   +O_{T_0}(\varepsilon/\rho_j).
\end{align*}
The two arguments converge in $C^2$ to $\alpha H$ and
$2b_1\alpha Y$ by \eqref{nc:Hcrit-limits} and
\eqref{nc:Hcrit-odd}. Therefore uniformly on $t\le T_0$,
\begin{align}
 \frac{\mathcal R_*^+}{q\varepsilon^2}
 &\longrightarrow\alpha^2\big(S(H)+4b_1^2\rho^2 S(Y)\big),\label{nc:even-local}\\
 \frac{\mathcal R_*^-}{q\varepsilon^2\rho_j}
 &\longrightarrow 2b_1\alpha^2 DS(H)[Y].\label{nc:odd-local}
\end{align}
In \eqref{nc:odd-local} the two normalized arguments enter
bilinearly. Thus no rate relative to $\rho_j$ is needed for
the even part, and the limit holds also at $b_1=0$.
In the full radial case $\rho=-p_1\sqrt\alpha/2$, so the
term $4b_1^2\rho^2 S(Y)$ also contributes to the scale projection.

\smallskip\noindent
\textit{Estimates outside the fixed ball.}
For $T_0\le t\le1/\ell$ the profile solves \eqref{nc:ode}
exactly, so $\mathcal R_*=\mathcal R$. We need a factor of
$\rho_j$ in the integral against $\Psi_1$, uniformly in $T_0$.
The bound for the scale projection follows from
\eqref{nc:refined-radial} and \eqref{nc:refined} since $Z\le C$.
For the translation projection, reflection in $\theta_n$ gives
\begin{align*}
 \left|\int_{\mathbb S^{n-1}}\Psi_1\mathcal R\,d\theta\right|
 &=\left|\int_{\mathbb S^{n-1}}\Psi_1\mathcal R^-\,d\theta\right|\\
 &\le C\frac{\ell}{Z}
   \big(\min(1,\rho_j Z/\ell)Q+\Lambda^{-2}UZG\big)
\end{align*}
by \eqref{nc:odd-tail}. The factor $\ell/Z$ from the test
function cancels the factor $Z/\ell$ in the odd part of the
error, since
\[
 \frac{\ell}{Z}\min(1,\rho_j Z/\ell)\le\rho_j,\qquad
 \frac{\ell}{Z}UZG=\ell UG .
\]
Combining the two estimates, we get
\begin{equation}\label{nc:angular-tail}
 \left|\int_{\mathbb S^{n-1}}\Psi_i\mathcal R\,d\theta\right|
       \le C(\rho_j^i Q+\Lambda^{-2}\ell^i UG),\qquad i=0,1 .
\end{equation}
By \eqref{nc:power-tail}, \eqref{nc:coeffs} and
\eqref{nc:G-integral},
\[
 \int_{t\ge T_0}a_* Q\,d\tau
 \le C\varepsilon^2\int_{T_0}^{1/\ell} t^{-\omega_*}\frac{dt}{t},
 \qquad
 \int_{t\ge T_0}a_*UG\,d\tau
 \le \mathfrak m\int_{-T}^0G\,d\tau\le C\mathfrak m.
\]
Since $\omega_*>0$, integration of \eqref{nc:angular-tail} gives
\begin{equation}\label{nc:ordinarytail}
 \left|\int_{t\ge T_0}\Psi_i\mathcal R_*\right|
 \le C\varepsilon^2\rho_j^i T_0^{-\omega_*}
          +C\Lambda^{-2}\mathfrak m\ell^i .
\end{equation}

\smallskip\noindent
\textit{Passage to the limit.}
On each fixed ball $\Psi_i\to\Phi_i$. By the round limit of
the profile and $s+2k=n$,
\[
 a_*q\,d\tau\,d\theta=e^{-s\zeta}q^k\,\frac{dt}t\,d\theta
 \longrightarrow (t/B)^n\,\frac{dt}t\,d\theta=dv_* .
\]
Near zero this equality with $dv_*$ is exact. The scale test is
even in $y_n$ and the translation test is odd. Thus on $t\le T_0$
we can replace $\mathcal R_*$ in the two integrals by
$\mathcal R_*^+$ and $\mathcal R_*^-$, respectively. By
\eqref{nc:even-local} and \eqref{nc:odd-local} the limits after
division by $\varepsilon^2\rho_j^i$ are
\begin{align*}
 &\alpha^2\int_{t\le T_0}\Phi_0
     \big(S(H)+4b_1^2\rho^2 S(Y)\big)\,dv_*,\\
 &2b_1\alpha^2\int_{t\le T_0}\Phi_1 DS(H)[Y]\,dv_* .
\end{align*}
Multiplying these limits by $-2p$ and extending the integrals
to $\mathbb R^n$ gives $\mathcal P_0$ and $\mathcal P_1$ by
\eqref{nc:F} and \eqref{nc:projection-limits}. Indeed,
$DS(H)[Y]=S(H+Y)-S(H)-S(Y)$. Since $H$ and $Y$ have uniformly
bounded coefficients, the growth bound following \eqref{nc:F}
and $\omega=n-2d-4>0$ give the same bound for both omitted tails,
\[
 C\int_{T_0}^\infty t^{2d+4}t^{-n-1}\,dt
 \le C T_0^{-\omega}.
\]

We now add the linear term and the integral over $t\ge T_0$.
Dividing \eqref{nc:linear-pair} and \eqref{nc:ordinarytail} by
$\varepsilon^2\rho_j^i$ bounds the sum of the two errors by
\[
 CT_0^{-\omega_*}
 +C\frac{\mathfrak m}{\rho_j^i}
 +C\Lambda^{-2}\frac{\mathfrak m}{\varepsilon^2}
     \left(\frac{\ell}{\rho_j}\right)^i .
\]
In the translation projection both mass errors vanish, since
\[
 \frac{\mathfrak m}{\rho_j}
 \le C\Lambda^{-2}\varepsilon\frac{\varepsilon}{\rho_j}\to0,
 \qquad
 \frac{\ell}{\rho_j}=\frac{2d_j}{|p_1|}\to0
\]
by \eqref{nc:mratio}, \eqref{nc:spacing} and \eqref{nc:odd-size}.
For $i=0$ we have $\mathfrak m\to0$, while the last term is
bounded by $C\Lambda^{-4}$.
Consequently for each fixed $T_0$ and $\Lambda$,
\begin{align*}
 &\limsup_{j\to\infty}\sup_{\alpha,b_1}
 \left|\frac{-2p}{\varepsilon^2\rho_j^i}
       \int\Psi_i(Lw+\mathcal R_*)-\mathcal P_i\right|\\
 &\hspace{12mm}\le C\big(T_0^{-\omega}+T_0^{-\omega_*}\big)
 +\begin{cases} C\Lambda^{-4}&i=0,\\ 0&i=1.\end{cases}
\end{align*}
The constants on the right are independent of $T_0,\Lambda$.
Letting $T_0\to\infty$ shows that the normalized translation
error is $o_\Lambda(1)$. In the scale projection
the remaining $O(\Lambda^{-4})$ term contributes at most
$C\Lambda^{-2}\mathfrak m$ before normalization, since
$\alpha\ge\alpha_->0$ in \eqref{nc:mratio}. Finally,
\eqref{nc:mass-pair} and \eqref{nc:mass-odd} give
\[
 -2p\int\Psi_0\mathcal G(0,0)=\frac{2p|\mathbb S^{n-1}|}{k}\mathfrak m,
 \qquad -2p\int\Psi_1\mathcal G(0,0)=0 .
\]
Substitution in \eqref{nc:pairing} proves \eqref{nc:end-scale}
and \eqref{nc:end-translation}.
\end{proof}

\subsection{The common zero of the two projections}

\begin{proof}[Proof of Theorem~\ref{sharpness}]
\textit{Signs of the leading terms.}
Take $P$ and $\alpha_-$ as in Lemma~\ref{nc:sign}. We first
choose $b_0$ so that the scale projection keeps its endpoint
signs as the center moves. By \eqref{nc:profiles},
\[
 H=A\left(P_\alpha(z)+\frac{p_1}2 b_1^2\right).
\]
Recall $I_A>0$ from \eqref{nc:A-mass}. By \eqref{nc:EL},
\eqref{nc:E1} and \eqref{nc:projection-limits},
\begin{align*}
 \frac{\mathcal P_0}{\alpha^2 I_A}
 &=E_0\left(P_\alpha+\frac{p_1}2 b_1^2\right)
    +4b_1^2\rho^2\frac{\mathcal F_0(Y)}{I_A}\\
 &=E_0(P_\alpha)+O(b_1^2),\\
 \frac{D\mathcal F_1(H)[Y]}{I_A}
 &=E_1(P_\alpha)+\frac{p_1}2 b_1^2 E_1(1).
\end{align*}
Here $E_0$ is quadratic, $E_1$ is linear and $\rho$ is bounded,
so the estimates are uniform for $\alpha_-\le\alpha\le1$.
By \eqref{nc:signs} and \eqref{nc:sign1} we can set
\[
 \delta:=\frac12\min\left\{E_0(P_{\alpha_-}),-E_0(P_1),
      \min_{\alpha_-\le\alpha\le1} E_1(P_\alpha)\right\}>0 .
\]
Choose $0<b_0\le1/2$ so that for $|b_1|\le b_0$ both corrections
are at most $\delta$ in absolute value. Thus, on the two pairs
of opposite edges,
\begin{align*}
 \mathcal P_0(\alpha_-,b_1)&\ge\delta\alpha_-^2 I_A,
 &\mathcal P_0(1,b_1)&\le-\delta\alpha_-^2 I_A,\\
 \mathcal P_1(\alpha,-b_0)&\le-2b_0\delta\alpha_-^2 I_A,
 &\mathcal P_1(\alpha,b_0)&\ge 2b_0\delta\alpha_-^2 I_A .
\end{align*}
These strict bounds are independent of $\Lambda$ and $j$.

\smallskip\noindent
\textit{Choice of the parameters.}
Divide \eqref{nc:end-scale} by $\varepsilon^2$ and
\eqref{nc:end-translation} by $\varepsilon^2\rho_j$.
By \eqref{nc:mratio} the respective right sides become
\begin{align*}
 &\mathcal P_0+
 \frac{2^{s+k+1}p|\mathbb S^{n-1}|}{k\Lambda^2}\alpha^{s/2}
      +O(\Lambda^{-4})+o_\Lambda(1),\\
 &\mathcal P_1+o_\Lambda(1).
\end{align*}
Choose $\Lambda$ large enough for Lemma~\ref{nc:nonlinear} and
so that the mass term and the $O(\Lambda^{-4})$ error together
are less than $\delta\alpha_-^2 I_A/2$ in absolute value.
Now fix $R$ small and $j_0$ large as in Sections~\ref{nc:background}
and~\ref{nc:weights}. In particular $s_{j_0}<R/8$.
Finally choose $j$ sufficiently large that the two uniform
$o_\Lambda(1)$ errors are smaller than $\delta\alpha_-^2 I_A/2$
and $b_0\delta\alpha_-^2 I_A$, respectively.
Since $\rho_j>0$, the coefficient of each $c_i$ on the left
is negative by \eqref{nc:D}. We obtain
\begin{equation}\label{nc:face-signs}
 c_0(\alpha_-,b_1)<0<c_0(1,b_1),\qquad
 c_1(\alpha,-b_0)>0>c_1(\alpha,b_0).
\end{equation}
\smallskip\noindent
\textit{A common zero.}
Consider the map that sends $(\alpha,b_1)$ to
$(\alpha-c_0,b_1+c_1)$ and then projects each coordinate onto
its interval in $[\alpha_-,1]\times[-b_0,b_0]$. This is a
continuous map of the rectangle into itself by
Lemma~\ref{nc:nonlinear}.
By \eqref{nc:face-signs}, on the left edge
$\alpha-c_0>\alpha_-$, and on the right edge
$\alpha-c_0<1$. Likewise $b_1+c_1>-b_0$ on the lower edge
and $b_1+c_1<b_0$ on the upper edge. Thus no boundary point
is fixed after projection.
Brouwer's fixed point theorem therefore gives an interior fixed
point. Projection onto an interval takes every point outside
the interval to an endpoint. Thus neither coordinate was changed
by the projection, and $\alpha-c_0=\alpha$, $b_1+c_1=b_1$.
This proves $c_0=c_1=0$.

\smallskip\noindent
\textit{Blow-up in a fixed conformal class.}
For each sufficiently large $j$ we use such a pair
$(\alpha,b_1)$. The constants $\Lambda,R,j_0$ were fixed before
choosing $j$, and the sum in \eqref{nc:ax-data} includes all
indices starting at $j_0$. Neither $\alpha$ nor $b_1$ occurs in
\eqref{nc:axisdata}--\eqref{nc:critH}. Thus all these solutions
belong to the same conformal class $[h]$.

The metric $g$ in \eqref{nc:metric} is smooth and $k$-admissible
by Section~\ref{nc:weights}. It now solves \eqref{nc:target}
by \eqref{nc:c-problem} and \eqref{nc:G}. By
\eqref{intro:normalization} put
\[
 g_j:=\binom nk^{1/k}g=e^{2u_j}h,\qquad
 u_j=u+\frac1{2k}\log\binom nk .
\]
Then $\sigma_k(g_j^{-1}A_{g_j})=1$ and the eigenvalues
remain in $\Gamma_k$ by homogeneity.
It remains to evaluate the conformal factor at the moving
center $X=a_j e_n$. Near $x=0$ the profile is $\log(B/t)$
and $r=\ell t$. Thus \eqref{nc:metric} gives
\[
 u=\log\frac{1+r^2}{2r}-\log\frac Bt-w
   =\log\frac{1+r^2}{2\ell B}-w .
\]
Since $B(0)=1$ and $w(0)=O(\varepsilon^2)$ by
\eqref{nc:fixed-cap}, we obtain
\[
 \max_{\mathbb S^n}u_j\ge u_j(a_j e_n)
 =\frac{1}{2k}\log\binom nk-\log(2\ell)+O(\varepsilon^2)
 \longrightarrow\infty ,
\]
where $\ell\asymp\lambda_j\to0$ uniformly by \eqref{nc:period}.
In particular, $\|\tr_h g_j\|_{L^\infty}=n e^{2\max u_j}\to\infty$,
so no subsequence can converge in $C^0$.
Section~\ref{nc:background} gives the required properties of $h$.
This proves Theorem~\ref{sharpness}.
\end{proof}

\medskip
\noindent\textit{The Ricci curvature on the neck.}
We check why the lower bound in \cite[Theorem~1.3]{linguyen}
fails for this sequence. Near $\tau=0$ we have $\mathcal H=0$,
so $g_j=\binom nk^{1/k} e^{-2(\zeta+w)}g_c$.
At $\tau=0$, $q=1/2$ and $\sigma=2^k e^{-2k\zeta_+}\to0$.
By \eqref{nc:vprime} we have $\zeta''(0)\to-\eta/2$.
Also $\|w\|_{2,\gamma;0}\le C/\Lambda^2$ by
\eqref{nc:weight-ends} and \eqref{nc:fixed}.
For a smooth function $v$ on the cylinder, \eqref{intro:schouten}
and \eqref{inner:conformal} give
\[
 \Ric_{e^{-2v}g_c}
 =\Ric_{g_c}+(n-2)(\nabla_{g_c}^2v+dv\otimes dv)
   +\big(\Delta_{g_c}v-(n-2)|dv|_{g_c}^2\big)g_c .
\]
Since $\Ric_{g_c}(\partial_\tau,\partial_\tau)=0$, the two terms
in $(\partial_\tau v)^2$ cancel in the radial component.
Take $v=\zeta+w$ and use the invariance of the covariant Ricci
tensor under constant rescaling. At $\tau=0$ this gives
\begin{align*}
 \Ric_{g_j}(\partial_\tau,\partial_\tau)
 &=(n-1)(\zeta''+w'')+\Delta_\theta w
             -(n-2)|\nabla_\theta w|^2\\
 &=-\frac{(n-1)\eta}{2}+O(\Lambda^{-2})+o_\Lambda(1).
\end{align*}
Choose $\Lambda$ large enough in the construction that the
$O(\Lambda^{-2})$ term is at most $(n-1)\eta/8$ in absolute value.
Since $g_j(\partial_\tau,\partial_\tau)=\binom nk^{1/k}
 e^{-2(\zeta_++w)}$ there, for all large $j$ we obtain
\begin{equation}\label{nc:neck-ricci}
 \left.\frac{\Ric_{g_j}(\partial_\tau,\partial_\tau)}
 {g_j(\partial_\tau,\partial_\tau)}\right|_{\tau=0}
 \le -c e^{2\zeta_+}\le -c'\lambda_j^{-2},
\end{equation}
since $\ell e^{\zeta_+}\asymp1$ and $\ell\asymp\lambda_j$ by
\eqref{nc:comp} and \eqref{nc:period}.

\section*{Use of generative AI}
OpenAI Codex assisted with the proofs, including the construction
of the examples, the polynomial calculations, the estimates on the neck
and the two projection equations. It also assisted with the literature search,
the English text and the \LaTeX\ source.

\end{document}